\documentclass[12pt, reqno]{amsart}
\usepackage{amsmath,mathtools,amssymb,latexsym,esint,cite,mathrsfs}
\usepackage{verbatim,wasysym}
\usepackage[left=2.6cm,right=2.6cm,top=2.0cm,bottom=2.2cm]{geometry}
\usepackage{tikz,enumitem,graphicx, subfig, microtype, color}
\usepackage{epic,eepic}
\usepackage{xurl,needspace}
\allowdisplaybreaks
\usepackage[colorlinks=true,urlcolor=blue, citecolor=red,linkcolor=blue,
linktocpage,pdfpagelabels, bookmarksnumbered,bookmarksopen]{hyperref}
\usepackage[hyperpageref]{backref}
\usepackage[english]{babel}
\numberwithin{equation}{section}
\hypersetup{pdftitle={Sharp stability thresholds and finite Morse index solutions of the Hartree equation},
 pdfauthor={Xiang Li, Minbo Yang, Xianmei Zhou},
 pdfsubject={Stable classical solutions and Riesz potentials}}

\newtheorem{theorem}{Theorem}[section]
\newtheorem{proposition}[theorem]{Proposition}
\newtheorem{lemma}[theorem]{Lemma}

\newtheorem{definition}[theorem]{Definition}
\newtheorem{remark}[theorem]{Remark}

\newcommand{\R}{\mathbb R}
\newcommand{\RN}{\mathbb R^N}
\newcommand{\Sn}{\mathbb S^{N-1}}
\newcommand{\dd}{\,\mathrm d}
\newcommand{\JL}{\mathrm{JL}}
\newcommand{\supp}{\operatorname{supp}}
\providecommand{\doi}[1]{\href{https://doi.org/#1}{\nolinkurl{doi:#1}}}
\SetEnumitemKey{(i)}{label=\textup{(\roman*)}}
\AddToHook{env/definition/before}{\Needspace{6\baselineskip}}
\setlist[enumerate]{label=\textup{(\roman*)}}

\begin{document}

\title[Stability and finite Morse index for the Hartree equation]
{Sharp stability thresholds and finite Morse index solutions of the Hartree equation}
\author[X.\ Li]{Xiang Li}
\author[M.\ Yang]{Minbo Yang\textsuperscript{*}}
\author[X.\ Zhou]{Xianmei Zhou}

\address{Xiang Li \newline\indent
Department of Mathematics, Huzhou Normal University, \newline\indent
Huzhou, Zhejiang 313000, People's Republic of China}
\email{xiangli@zjnu.edu.cn}

\address{Minbo Yang \newline\indent
School of Mathematical Sciences, Zhejiang Normal University, \newline\indent
Jinhua, Zhejiang 321004, People's Republic of China}
\email{mbyang@zjnu.edu.cn}

\address{Xianmei Zhou \newline\indent
School of Mathematical Sciences, Zhejiang Normal University, \newline\indent
Jinhua, Zhejiang 321004, People's Republic of China}
\email{xmzhou@zjnu.edu.cn}

\thanks{\textsuperscript{*}Corresponding author.}

\begin{abstract}
In this paper, we study classical solutions to the Hartree equation
\[
 -\Delta u=(I_\alpha*|u|^p)|u|^{p-2}u
 \quad\text{in }\mathbb R^N,
\]
where $0<\alpha<N$, $p\geq2$ and $I_\alpha$ is the Riesz
potential of order $\alpha$.
Firstly, we establish a sharp Joseph--Lundgren-type criterion
for the existence of nontrivial stable solutions.
We prove that every stable solution is trivial if $N\leq10$.
For $N\geq11$, the admissible exponents form a closed half-line
if $0<\alpha\leq2$ and a bounded interval, whenever nonempty,
if $2<\alpha<N$. In the latter case, $N=33$ is the smallest
dimension in which this interval can contain its upper endpoint.
Moreover, by means of a sharp comparison inequality for Riesz
energies and Hardy-type estimates, we obtain a sharp lower bound
for the optimal stability constant of nontrivial stable solutions.
We show that each such solution attaining this bound is asymptotic
at infinity to the positive homogeneous solution up to a change of sign.
Secondly, we prove that the only additional admissible exponent
for solutions of finite Morse index or solutions stable outside
a compact set is the critical exponent $p_c=(N+\alpha)/(N-2)$,
provided that $N>2$ and $p_c\geq2$.
At $p=p_c$, finite Morse index, stable outside a compact set
and finite energy are equivalent.
Finally, by a rescaling argument, we derive sharp universal
a priori estimates for stable solutions in arbitrary proper
domains, independently of the exterior values.
\end{abstract}
\maketitle

\section{Introduction and main results}\label{sec:intro}
In this paper, we study stable solutions and solutions of finite
Morse index to the following static Hartree equation
\begin{equation}\label{eq:e}
 -\Delta u=(I_\alpha*|u|^p)|u|^{p-2}u
 \quad\text{in }\RN,\qquad 0<\alpha<N,\qquad 2\le p<\infty,
\end{equation}
where the Riesz kernel is given by
\[
 I_\alpha(x)=c_{N,\alpha}|x|^{\alpha-N},\qquad
 c_{N,\alpha}=\frac{\Gamma((N-\alpha)/2)}
 {2^\alpha\pi^{N/2}\Gamma(\alpha/2)}.
\]

To explain the motivation for our study, we first recall some
results on the classification of solutions to the Lane--Emden
equation \cite{CGS,CL,GS}
\begin{equation}\label{eq:LE}
 -\Delta u=|u|^{q-1}u
 \quad\text{in }\RN,\qquad q>1.
\end{equation}
An important exponent in the study of stable solutions to
\eqref{eq:LE} is the Joseph--Lundgren exponent \cite{GrNW,JL},
\[
 q_{\JL}(N)=
 \begin{cases}
 +\infty, & N\le10,\\[2mm]
 \displaystyle 1+\frac{4}{N-4-2\sqrt{N-1}}, & N\ge11.
 \end{cases}
\]
In fact, for $N\ge3$ and $q>(N+2)/(N-2)$, it follows from the
sharp Hardy inequality that the positive singular homogeneous solution to
\eqref{eq:LE} is stable if and only if $q\ge q_{\JL}(N)$.
Gui, Ni and Wang \cite{GNW} showed that the same exponent also
arises in the study of the stability of positive radial steady
states of the corresponding semilinear heat equation.

For classical solutions of arbitrary sign, Farina \cite{Farina}
proved sharp Liouville-type theorems for stable solutions and
solutions of finite Morse index. More precisely, \eqref{eq:LE}
admits a nontrivial stable classical solution if and only if
$q\ge q_{\JL}(N)$. If we consider solutions of finite Morse index,
the only additional exponent is the Sobolev critical exponent
$q=(N+2)/(N-2)$ for $N\ge3$.

These results have been extended to quasilinear equations,
weighted equations and equations of higher order
\cite{DFSV,DDG,DDWW,FW}. For the fractional Lane--Emden equation,
D\'avila, Dupaigne and Wei \cite{DDW} obtained analogous
classification results.

Motivated by the above results, we are interested in the
classification of stable solutions to the Hartree equation
\eqref{eq:e}. More precisely, for which values of $p$ does
\eqref{eq:e} admit nontrivial stable solutions in $\mathbb R^N$?

It is worth pointing out that the range of admissible exponents
for the Lane--Emden equation \eqref{eq:LE}, whenever nonempty,
is a half-line. For the Hartree equation this range of $p$ may
be bounded from above. In fact, when $\alpha>2$, the homogeneous
profile decays more slowly at infinity as $p$ increases. Hence
the integral defining the Riesz potential of its $p$-th power
diverges at infinity for $p$ sufficiently large. Moreover, when
$N$ is sufficiently large, the homogeneous solution may lose its stability
while the integral is still convergent. We shall determine the
precise range of $p$ for which \eqref{eq:e} admits nontrivial
stable solutions and characterize both endpoints of this range.

Before stating our main results, we introduce some definitions.
By a classical solution to \eqref{eq:e} we mean a real-valued
function $u\in C^2(\RN)$ which satisfies \eqref{eq:e} pointwise
and for which
\begin{equation}\label{eq:tail}
 \int_{\RN}\frac{|u(x)|^p}{(1+|x|)^{N-\alpha}}\dd x<\infty .
\end{equation}
For any real-valued $\varphi\in C_c^1(\RN)$, we consider the
quadratic form associated with the linearized equation
\[
 Q_u[\varphi]=\int_{\RN}|\nabla\varphi|^2\dd x-\mathcal B_u[\varphi],
\]
where
\begin{equation}\label{eq:stab}
 \begin{aligned}
 \mathcal B_u[\varphi]={}&(p-1)\int_{\RN}
      (I_\alpha*|u|^p)(x)|u(x)|^{p-2}\varphi(x)^2\dd x\\
 &+p\iint_{\RN\times\RN} I_\alpha(x-y)
 |u(x)|^{p-2}u(x)\varphi(x)\,|u(y)|^{p-2}u(y)\varphi(y)\dd x\dd y .
 \end{aligned}
\end{equation}
In the case $p=2$, we take $|u|^0=1$ even at the zeros of
the solution.

\begin{definition}\label{def:stable}
Let $u$ be a classical solution to \eqref{eq:e}.
\begin{itemize}
\item We say that $u$ is \emph{stable} if
\[
 Q_u[\varphi]\geq0
 \quad\text{for all }\varphi\in C_c^1(\RN).
\]

\item We say that $u$ has \emph{finite Morse index} $m\geq0$ if
$m$ is the maximal dimension of a subspace $X\subset C_c^1(\RN)$
on which
\[
 Q_u[\varphi]<0
 \quad\text{for all }\varphi\in X\setminus\{0\}.
\]

\item We say that $u$ is \emph{stable outside a compact set} if
there exists a compact set $K\subset\RN$ such that
\[
 Q_u[\varphi]\geq0
 \quad\text{for all }\varphi\in C_c^1(\RN\setminus K).
\]
\end{itemize}
\end{definition}

Since the compact set in the last assertion can be enlarged, we
may take $K=\overline{B_R}$ for some $R>0$. We shall also use
the following optimal stability constant
\begin{equation}\label{eq:Lambda}
 \Lambda(u):=\sup_{0\ne\varphi\in C_c^1(\RN)}
 \frac{\mathcal B_u[\varphi]}{\displaystyle\int_{\RN}|\nabla\varphi|^2\dd x}.
\end{equation}
It follows from the definition that $u$ is stable if and only if
$\Lambda(u)\leq1$. This is also equivalent to saying that the
Morse index of the solution is zero.

For the Newtonian potential, i.e., $\alpha=2$, Lei \cite{Lei}
reduced \eqref{eq:e} to a local system and determined the range
of exponents for the existence of positive stable solutions.
The normalization of the kernel can be taken into account by
multiplying the solution by a positive constant. Zhao \cite{Zhao}
considered solutions of finite Morse index in the subcritical
case for $p>2$. For the corresponding weighted equations, we
refer to Dong and He \cite{DH} and Li, Yang and Zhou
\cite[Theorems~1.11 and~1.13]{LYZ}. If one retains only the
first term in \eqref{eq:stab}, one obtains the weaker notion of
stability described in \cite[Definition~1.8]{LYZ}.

For $N>2$, $p>2$ and $\alpha>\max\{0,N-4\}$, Le
\cite[Theorem~1.2]{Le} proved that every stable $C^1$ weak
solution vanishes identically, without any assumption on its
sign. A quasilinear analogue was obtained in \cite{LePL}.
Concerning positive solutions, Guo, Niu, Tang and Wang
\cite[Theorem~1.1]{GNTW} proved a nonexistence result for
$N\ge3$ and $p<(N+\alpha)/(N-2)$ without assuming stability.
Indeed, their system reduces to \eqref{eq:e} if we take equal
components, equal exponents and $\mu=N-\alpha$, and then
rescale the amplitude.

In order to see the role of the interaction term, let us first
consider the case $p=2$. Testing \eqref{eq:e} with $u\eta^2$ and
the stability inequality with $u\eta$, where $\eta\in C_c^1(\RN)$,
we obtain by subtraction
\[
 2\iint I_\alpha(x-y)|u(x)|^2|u(y)|^2\eta(x)\eta(y)\dd x\dd y
 \le\int |u|^2|\nabla\eta|^2 .
\]
Thus the local term in $\mathcal B_u$ cancels, and the above
estimate comes entirely from the interaction term. For $p>2$,
we have to estimate both terms in order to obtain the sharp
exponent. For this purpose, in Proposition~\ref{prop:comparison}
we establish a sharp inequality comparing two Riesz energies
in which the same power weight is distributed differently
between the two variables.

We next recall the scaling of the equation. Let
\begin{equation}\label{eq:par}
 \beta=\frac{\alpha+2}{2(p-1)} .
\end{equation}
For any $y\in\RN$ and $\rho>0$, let
$u_\rho(x)=\rho^\beta u(y+\rho x)$. By a change of variables in
the convolution integral, we obtain
\[
 (I_\alpha*|u_\rho|^p)(x)=\rho^{p\beta-\alpha}(I_\alpha*|u|^p)(y+\rho x).
\]
Since $2\beta(p-1)-\alpha=2$, we see that both \eqref{eq:e}
and the quotient in \eqref{eq:Lambda} are invariant under the
corresponding scaling.

%\subsection{Stable solutions and Joseph--Lundgren thresholds}

Our first result gives a necessary and sufficient condition
for the existence of nontrivial stable solutions. We shall see
that this condition is closely related to the decay and
stability of the singular homogeneous solution.

\begin{theorem}\label{th:main}
Let $N\le2$. Then any stable classical solution to \eqref{eq:e}
is identically zero. For $N>2$, \eqref{eq:e} admits a nontrivial
stable classical solution if and only if
\begin{equation}\label{eq:criterion}
 \begin{gathered}
 p>\frac{N+\alpha}{N-2},\qquad p\beta>\alpha,\\[2pt]
 \beta(N-2-\beta)\left[
 p-1+p\frac{\Gamma(\frac{N-\alpha}{4})^2
             \Gamma(\frac{p\beta}{2})\Gamma(\frac{N+\alpha-p\beta}{2})}
            {\Gamma(\frac{N+\alpha}{4})^2
             \Gamma(\frac{p\beta-\alpha}{2})\Gamma(\frac{N-p\beta}{2})}
 \right]\le\frac{(N-2)^2}{4}.
 \end{gathered}
\end{equation}
Moreover, if \eqref{eq:criterion} holds, there exists a positive
radial stable classical solution $U$ satisfying $U(0)=1$.
For this solution, $U'(r)<0$ for all $r>0$, $r\mapsto r^\beta U(r)$
is strictly increasing on $(0,\infty)$ and
\begin{equation}\label{eq:asym}
 \lim_{r\to\infty}r^\beta U(r)=A=\left[
 2^\alpha\beta(N-2-\beta)
 \frac{\Gamma(\frac{p\beta}{2})\Gamma(\frac{N+\alpha-p\beta}{2})}
      {\Gamma(\frac{p\beta-\alpha}{2})\Gamma(\frac{N-p\beta}{2})}
 \right]^{1/(2p-2)} .
\end{equation}
\end{theorem}

In order to explain the three inequalities in
Theorem~\ref{th:main}, for $N>2$ we set
\[
 h=\frac{N-2}{2},\qquad k=\frac{N-\alpha}{2},\qquad a=h-\beta.
\]
By a direct calculation, the first two inequalities in
\eqref{eq:criterion} hold if and only if $0<a<k$. In this case,
$S(x)=A|x|^{-\beta}$, where $A$ is given by \eqref{eq:asym},
is a singular solution to \eqref{eq:e} in $\RN\setminus\{0\}$.

To study its stability, for $|s|<k$ we let
\begin{equation}\label{eq:M}
 M(s)=2^{-\alpha}
 \frac{\Gamma((k+s)/2)\Gamma((k-s)/2)}
 {\Gamma((k+\alpha+s)/2)\Gamma((k+\alpha-s)/2)},
 \qquad R(s)=\frac{M(0)}{M(s)} .
\end{equation}
We extend $R$ continuously to the right endpoint by setting
$R(k)=0$. Noticing that $p\beta=(N+\alpha)/2-a$,
$p\beta-\alpha=k-a$ and $N-p\beta=k+a$, we may rewrite the last
inequality in \eqref{eq:criterion} as $\kappa\le1$, where
\begin{equation}\label{eq:kappa}
 \kappa=\frac{4\beta(N-2-\beta)}{(N-2)^2}
 \left(p-1+p\,\frac{M(0)}{M(a)}\right),\qquad
 A^{2p-2}=\frac{\beta(N-2-\beta)}{M(a)}.
\end{equation}
In Lemma~\ref{lem:sing}, we shall prove that the optimal stability
constant of $S$ is $\kappa$. Consequently, the last inequality
in \eqref{eq:criterion} holds if and only if $S$ is stable.

We next determine how the range of admissible exponents depends
on the dimension and the order of the Riesz potential.
Denote by $\mathcal P_{N,\alpha}$ the set of all $p\ge2$ for which
\eqref{eq:e} admits a nontrivial stable classical solution.
We define the Joseph--Lundgren exponent for the Hartree equation by
\[
 p_{\JL}(N,\alpha):=\inf\mathcal P_{N,\alpha},
 \qquad \inf\varnothing=+\infty.
\]
To determine the other endpoint, we first observe that, for
$\alpha>2$, the integrability condition $p\beta>\alpha$ is
equivalent to
\[
 p<p_*:=\frac{2\alpha}{\alpha-2}.
\]
It is natural to ask whether the homogeneous solution remains
stable as $p$ increases to $p_*$. The following result shows
that the answer depends on the dimension and on the order of
the Riesz potential.

\begin{theorem}\label{th:interval}
For $N\le10$, we have $\mathcal P_{N,\alpha}=\varnothing$.
For $N\ge11$, let $\alpha_0=N-2-2\sqrt{N-1}$. Then the following
assertions hold.
\begin{enumerate}[(i)]
\item For $0<\alpha\le2$, we have
$\mathcal P_{N,\alpha}=[p_{\JL},\infty)$ with $p_{\JL}<\infty$.
In particular, for the Newtonian potential,
\begin{equation}\label{eq:Newton}
 p_{\JL}(N,2)=\max\left\{2,\,
 1+\frac{4}{N-4-2\sqrt{N-1}}\right\}.
\end{equation}
\item For $11\le N\le32$ and $2<\alpha<N$, we have
\[
 \mathcal P_{N,\alpha}=
 \begin{cases}
 [p_{\JL},p_*),&2<\alpha<\alpha_0,\\
 \varnothing,&\alpha_0\le\alpha<N.
 \end{cases}
\]

\item For $N\ge33$, there exists a unique
$\alpha_1=\alpha_1(N)\in(\alpha_0,N-4)$ such that for $2<\alpha<N$
\[
 \mathcal P_{N,\alpha}=
 \begin{cases}
 [p_{\JL},p_*),&2<\alpha\le\alpha_0,\\
 [p_{\JL},p_+],&\alpha_0<\alpha<\alpha_1,\\
 \{p_{\JL}\},&\alpha=\alpha_1,\\
 \varnothing,&\alpha_1<\alpha<N.
 \end{cases}
\]
Here $p_{\JL}<p_+<p_*$ for $\alpha_0<\alpha<\alpha_1$.
\end{enumerate}
In \textup{(ii)} and \textup{(iii)}, the intervals denoted by
$[p_{\JL},p_*)$ are all nonempty.
\end{theorem}

It follows from Theorem~\ref{th:interval} that the upper endpoint
can arise in two ways. In fact, for $p=p_*$ we have
$p\beta=\alpha$. Hence the integral defining the Riesz potential
of $|\cdot|^{-p\beta}$ diverges logarithmically at infinity.
On the other hand, if the upper endpoint is $p_+<p_*$, the
homogeneous solution is still well defined there and its optimal
stability constant satisfies $\kappa=1$.

For the fractional Hardy--H\'enon equation, Hasegawa, Ikoma and
Kawakami \cite[Theorem~1.3(ii)]{HIK} obtained two Joseph--Lundgren
thresholds for certain positive weights and small fractional
orders. For the Hartree equation, the two endpoints coincide
when $\alpha=\alpha_1(N)$ and $N\ge33$. In this case there is
exactly one admissible exponent. By Proposition~\ref{prop:transition},
it is greater than $2$ for $33\le N\le50$ and is equal to $2$
for all sufficiently large $N$.

%\subsection{Finite Morse index and stability at infinity}

We now consider two other classes of solutions, namely, solutions
of finite Morse index and solutions stable outside a compact set.
For local semilinear elliptic equations, any solution of finite
Morse index is stable outside a compact set
\cite[Remark~3.1]{ChenLiao}. The usual proof consists in choosing
test functions with pairwise disjoint supports. For the Hartree
equation, however, the interaction term in \eqref{eq:stab} may
give rise to nonzero cross terms even for such test functions.
In order to study the relation between the two classes of
solutions, we introduce
\begin{equation}\label{eq:infinity}
 \Lambda_R(u)=
 \sup_{0\ne\varphi\in C_c^1(\RN\setminus\overline B_R)}
 \frac{\mathcal B_u[\varphi]}{\int|\nabla\varphi|^2},
 \qquad
 \Lambda_\infty(u)=\lim_{R\to\infty}\Lambda_R(u).
\end{equation}
Since $\Lambda_R(u)$ is nonincreasing with respect to $R$, the
above limit exists. By definition, a solution is stable outside
a compact set if and only if $\Lambda_R(u)\le1$ for some $R>0$.
For $N>2$, we shall show that every solution of finite Morse
index satisfies $\Lambda_\infty(u)\le1$ (see
Proposition~\ref{prop:essential}).

The following theorem shows that the admissible exponents are
the same for the two classes. Moreover, at the critical exponent
we can characterize both classes in terms of the energy.

\begin{theorem}\label{th:index}
If $N\le2$, any classical solution to \eqref{eq:e} which has
finite Morse index or is stable outside a compact set must
vanish identically.
\begin{enumerate}[(i)]
\item For $N>2$, \eqref{eq:e} admits a nontrivial classical
solution of finite Morse index if and only if
\begin{equation}\label{eq:indexrange}
 p\in\mathcal P_{N,\alpha}
 \quad\text{or}\quad p=\frac{N+\alpha}{N-2}\ge2.
\end{equation}
This is also a necessary and sufficient condition for the existence
of a nontrivial classical solution stable outside a compact set.

\item Suppose that $N>2$ and $p=(N+\alpha)/(N-2)\ge2$.
A classical solution $u$ has finite Morse index if and only if
it is stable outside a compact set. Each of these properties
holds if and only if
\[
 \int_{\RN}|\nabla u|^2+
 \iint_{\RN\times\RN} I_\alpha(x-y)|u(x)|^p|u(y)|^p\dd x\dd y
 <\infty .
\]
In this case we have $\Lambda_\infty(u)=0$. Furthermore, there
exists a positive solution whose Morse index is one.

\item Let $p\ge2$. If a classical solution has Morse index
$m<\infty$, then the number of its bounded nodal domains is
at most $m$.
\end{enumerate}
\end{theorem}

For $N>2$, if $\Lambda_\infty(u)<1$, the solution has finite
Morse index and is stable outside a compact set by
Proposition~\ref{prop:essential}. Since either of these properties
implies that $\Lambda_\infty(u)\le1$, the two classes can differ
only in the case $\Lambda_\infty(u)=1$.

%\subsection{Optimal stability constants, rigidity and interior estimates}

In the supercritical case, we are also interested in the
asymptotic behavior of solutions at infinity. We first show
that the optimal stability constant of the singular homogeneous
solution is a sharp lower bound for $\Lambda_\infty(u)$.
We then give sufficient conditions under which the asymptotic
profile of $u$ coincides, up to a change of sign, with the
singular homogeneous solution.

\begin{theorem}\label{th:rigid}
Let $N>2$ and $p>(N+\alpha)/(N-2)$. Assume that $u$ is a
nontrivial classical solution to \eqref{eq:e} which has finite
Morse index or is stable outside a compact set.
\begin{enumerate}[(i)]
\item We have $0<a<k$ and
\begin{equation}\label{eq:exteriorlower}
 \kappa\le\Lambda_\infty(u)\le\min\{1,\Lambda(u)\}.
\end{equation}
The first inequality is sharp. In fact, the positive radial
solution $U$ obtained in Theorem~\ref{th:main} satisfies
$\Lambda_\infty(U)=\Lambda(U)=\kappa$.

\item Assume that $\kappa=1$ or that $\Lambda_R(u)\le\kappa$
for some $R>0$. Then $u$ has precisely one unbounded nodal
domain. Moreover, there exists $\sigma\in\{-1,1\}$ such that
\begin{equation}\label{eq:limit}
 \rho^\beta u(\rho\,\cdot)\longrightarrow \sigma S
 \quad\text{in } C^2_{\mathrm{loc}}(\RN\setminus\{0\})
 \qquad(\rho\to\infty).
\end{equation}
\item If $u$ is stable in $\RN$, we have
$\kappa\le\Lambda_\infty(u)\le\Lambda(u)\le1$.
If $\Lambda(u)=\kappa$, then \eqref{eq:limit} holds for some
$\sigma\in\{-1,1\}$ and $\sigma u>0$ in $\RN$.
In particular, this is the case for any nontrivial stable
solution in $\RN$ provided that $\kappa=1$.
\end{enumerate}
\end{theorem}

We point out that, if $\Lambda_\infty(u)=\kappa<1$, the
monotonicity of the exterior constants alone does not imply
that $\Lambda_R(u)=\kappa$ for some finite $R$. On the other
hand, a globally stable solution has no bounded nodal domain
by Theorem~\ref{th:index}. Hence the sign of the limit in
\eqref{eq:limit} determines the sign of $u$ in the whole
space $\RN$.

For the supercritical Lane--Emden system, Dupaigne, Ghergu and
Hajlaoui \cite{DGH} investigated the Joseph--Lundgren curve in
high dimensions under the assumption of asymptotic homogeneity.
For the local $p$-Laplace equation, Le \cite[Theorem~5]{LeJL}
proved a rigidity result for homogeneous solutions at the
threshold. In Theorem~\ref{th:rigid}, the asymptotic homogeneity
follows from the convergence of the whole family of dilations.

It remains open whether a globally stable solution attaining
the sharp lower bound is unique up to a change of sign,
translation and dilation. In Section~\ref{sec:profiles}, we
shall construct nonradial stable solutions satisfying
$\Lambda(u)>\kappa$.

Finally, we consider the a priori estimates for stable solutions
in general domains. One of the applications of Liouville-type
theorems is to obtain such estimates by a rescaling argument.
For the Hartree equation, a difficulty arises from the fact that
the value of the Riesz potential at an interior point depends
also on the values of the solution outside the domain. Thus we
ask under what conditions the estimates can be made independent
of these exterior values.

Let $\Omega$ be a nonempty proper open subset of $\RN$ and denote
$d(x)=\operatorname{dist}(x,\partial\Omega)$. We say that a
measurable function $u$ on $\RN$ satisfying \eqref{eq:tail}
is a classical solution in the domain if $u\in C^2(\Omega)$
and \eqref{eq:e} holds in $\Omega$. In the stability inequality
we take $\varphi\in C_c^1(\Omega)$, whereas the convolution is
taken over $\RN$. We impose no matching condition across
$\partial\Omega$.

In passing to the limit after rescaling, the part of the
potential due to points far away from the origin need not vanish.
It may give rise to a local term of power $p-1$. This is why the
Joseph--Lundgren exponent of the Lane--Emden equation
\eqref{eq:LE} also occurs in the following result. Let
\[
 p_0=1+q_{\JL}(N).
\]

\begin{theorem}\label{th:local}
Assume that $0<\alpha<N$ and $p\geq2$.
\begin{enumerate}[(i)]
\item Suppose that $p\notin\mathcal P_{N,\alpha}$ and $p<p_0$.
There exists a constant $C=C(N,\alpha,p)>0$ such that
for any nonempty proper open subset $\Omega$ of $\RN$ and any
stable solution $u$ to \eqref{eq:e} in $\Omega$, we have
\begin{equation}\label{eq:local}
\begin{aligned}
 &d(x)^\beta |u(x)|+d(x)^{\beta+1}|\nabla u(x)|\\
 &\quad+d(x)^2(I_\alpha*|u|^p)(x)|u(x)|^{p-2}
 \leq C
\end{aligned}
\end{equation}
for any $x\in\Omega$. Moreover, when $p\beta>\alpha$, it
suffices to assume that $p\notin\mathcal P_{N,\alpha}$.

\item Suppose that $p\in\mathcal P_{N,\alpha}$ or $p\geq p_0$.
Then there exists a sequence of radial functions
\[
 u_j\in C_c(\RN)\cap C^2(B_1),
\]
which are nonnegative in $\RN$ and positive on $\overline B_1$,
such that each $u_j$ is a stable solution to \eqref{eq:e} in $B_1$ and
\[
 (I_\alpha*|u_j|^p)(0)|u_j(0)|^{p-2}
 \longrightarrow+\infty.
\]
\end{enumerate}
\end{theorem}

In the case $p=2$, the last term on the left-hand side of
\eqref{eq:local} gives an estimate of the Riesz potential itself.

It is worth noting that the above estimate may hold again for
exponents larger than the upper endpoint of the stability interval.
In fact, for $\alpha_0<\alpha\le\alpha_1$ and $N\ge33$, we put
$p_+=p_{\JL}$ if the interval consists of a single point. Then
$p_+<p_*<p_0$, and \eqref{eq:local} holds precisely for the
exponents in
\[
 [2,p_{\JL})\ \cup\ (p_+,p_0).
\]
To see this, it suffices to observe that $p_*=2+4/(\alpha-2)$
is equal to $p_0$ at $\alpha=\alpha_0$ and is strictly decreasing
thereafter.

\medskip

The rest of this paper is organized as follows. In
Section~\ref{sec:riesz}, we establish a sharp comparison inequality
for Riesz energies. In Section~\ref{sec:necessary}, we derive
energy estimates and study the critical case. Combining these
estimates with the comparison inequality, in Section~\ref{sec:rigidity}
we obtain the sharp lower bound for $\Lambda_\infty(u)$ and
determine the asymptotic behavior of solutions under the
hypotheses stated above. In Section~\ref{sec:exist}, we complete
the proof of the existence criterion by constructing positive
radial stable solutions. In Section~\ref{sec:shape}, we determine
the endpoints of the stability interval. Section~\ref{sec:profiles}
is devoted to the estimate of the number of bounded nodal domains
and the construction of nonradial stable solutions. In
Section~\ref{sec:local}, we prove the interior estimate and show
that it is sharp. Finally, in Appendix~\ref{app:dimension}, we
give the estimates for the gamma function which account for
the critical dimension $N=33$.

\medskip

\noindent\textit{Notation.}
We denote by $B_r(y)$ the open ball of radius $r$ centered at
$y$ and write $B_r=B_r(0)$. Unless otherwise indicated by the
variables of integration, all integrals without a specified domain
are taken over $\RN$. Throughout this paper, $C$ denotes a
positive constant which may vary from line to line. Its dependence
on quantities other than the fixed parameters will be indicated
when necessary.

\section{A sharp comparison inequality for Riesz energies}\label{sec:riesz}

In this section, we establish a comparison inequality for the
two Riesz energies arising in the study of stable solutions.
Let $\eta\in C_c^1(\RN)$. Testing \eqref{eq:e} with $u\eta^2$
and the stability inequality with $u\eta$, we
obtain two nonlocal terms. By interchanging the variables of
integration and using the symmetry of the Riesz kernel, we have
\begin{align*}
 &\int_{\RN}(I_\alpha*|u|^p)(x)|u(x)|^p\eta(x)^2\,\dd x
 -\iint_{\RN\times\RN}
 \frac{c_{N,\alpha}|u(x)|^p|u(y)|^p\eta(x)\eta(y)}
      {|x-y|^{N-\alpha}}\,\dd x\dd y\\
 &\qquad=
 \frac12\iint_{\RN\times\RN}
 \frac{c_{N,\alpha}|u(x)|^p|u(y)|^p}
      {|x-y|^{N-\alpha}}
 \big(\eta(x)-\eta(y)\big)^2\,\dd x\dd y
 \ge 0.
\end{align*}
It follows that the second integral on the left-hand side is
bounded from above by the first one. However, in the proof of
the sharp lower bound in Section~\ref{sec:rigidity}, we need
an estimate in the opposite direction. For this purpose, we
first consider power weights. We shall estimate the error due
to the cutoff when we apply the result.

Recall that $k=(N-\alpha)/2$ and that $M$ is given by
\eqref{eq:M}. For $0\le s<k$, it follows from the sharp
Stein--Weiss inequality \cite[Theorem~2]{Beckner} that
\[
 \iint_{\RN\times\RN}
 \frac{c_{N,\alpha}|x|^{-s}|y|^s f(x)f(y)}
      {|x-y|^{N-\alpha}}\,\dd x\dd y
 \le M(s)\int_{\RN}|x|^\alpha |f(x)|^2\,\dd x
\]
for any bounded real-valued measurable function $f$ supported
in a compact annulus. Taking $s=0$, we obtain an upper bound
for the unweighted energy in terms of the same weighted $L^2$
norm. These two upper bounds do not give a comparison of the
energies. In the following proposition, we obtain such a
comparison by estimating the ratio of the corresponding
Fourier multipliers for each spherical harmonic.

\pagebreak[3]
\begin{proposition}\label{prop:comparison}
Let $N>2$, $0<\alpha<N$ and $0\leq s<(N-\alpha)/2$.
For every bounded real-valued measurable function $f$ supported
in a compact annulus, we have
\begin{equation}\label{eq:comparison}
\begin{aligned}
 \iint_{\RN\times\RN}
 \frac{|x|^{-s}|y|^s f(x)f(y)}{|x-y|^{N-\alpha}}\dd x\dd y
 \leq \frac{M(s)}{M(0)}
 \iint_{\RN\times\RN}\frac{f(x)f(y)}{|x-y|^{N-\alpha}}\dd x\dd y.
\end{aligned}
\end{equation}
More generally, for any two such functions $f$ and $g$,
\begin{equation}\label{eq:bilinear}
\begin{aligned}
 &\left|\iint_{\RN\times\RN}
 \frac{|x|^{-s}|y|^s f(x)g(y)}{|x-y|^{N-\alpha}}\dd x\dd y\right|\\
 &\quad\leq \frac{M(s)}{M(0)}
 \left(\iint_{\RN\times\RN}
 \frac{f(x)f(y)}{|x-y|^{N-\alpha}}\dd x\dd y\right)^{1/2}\\
 &\qquad\quad\times
 \left(\iint_{\RN\times\RN}
 \frac{g(x)g(y)}{|x-y|^{N-\alpha}}\dd x\dd y\right)^{1/2}.
\end{aligned}
\end{equation}
Both inequalities are sharp even in the class of nonnegative
radial functions. If $s>0$, equality in \eqref{eq:bilinear}
holds only if at least one of $f$ and $g$ vanishes almost everywhere.
Moreover, \eqref{eq:comparison} remains valid for every
nonnegative measurable function $f$ on $\RN$, with the integrals
understood in the extended sense.
\end{proposition}

\begin{proof}
We first prove \eqref{eq:bilinear}.
Write $x=e^t\theta$ and $y=e^\tau\omega$, with
$t,\tau\in\R$ and $\theta,\omega\in\Sn$, and set
\[
 F(t,\theta)=e^{(N+\alpha)t/2}f(e^t\theta),
 \qquad
 G(t,\theta)=e^{(N+\alpha)t/2}g(e^t\theta).
\]
Since
\[
 |x-y|^2=2e^{t+\tau}
 \big(\cosh(t-\tau)-\theta\cdot\omega\big),
 \qquad
 \dd x=e^{Nt}\dd t\dd\theta,
\]
a change of variables yields
\begin{equation}\label{fg1}
    \begin{aligned}
 &\iint_{\RN\times\RN}
 \frac{c_{N,\alpha}|x|^{-s}|y|^sf(x)g(y)}
 {|x-y|^{N-\alpha}}\,\dd x\dd y\\
 &\qquad=
 \int_{\R\times\Sn}\int_{\R\times\Sn}
 e^{-s(t-\tau)}K(t-\tau,\theta,\omega)
 F(t,\theta)G(\tau,\omega)
 \,\dd\tau\dd\omega\dd t\dd\theta\\
 &\qquad=\langle F,T_sG\rangle_{L^2(\R\times\Sn)},
\end{aligned} 
\end{equation}
where
\[
 K(v,\theta,\omega)
 =
 \frac{c_{N,\alpha}}
 {[2(\cosh v-\theta\cdot\omega)]^k} \quad \text{with}~ k=\frac{N-\alpha}{2},
\]
and $T_s$ is the integral operator defined by
\[
 (T_sG)(t,\theta)
 =
 \int_\R\int_{\Sn}
 e^{-s(t-\tau)}K(t-\tau,\theta,\omega)
 G(\tau,\omega)\,\dd\omega\dd\tau.
\]
Here $\dd\theta$ and $\dd\omega$ denote the standard surface
measure on $\Sn$.

Since
$
 2(\cosh v-\theta\cdot\omega)
 =
 2(\cosh v-1)+|\theta-\omega|^2,
$
we have
$
 K(v,\theta,\omega)
 \leq \frac{c_{N,\alpha}}
 {(v^2+|\theta-\omega|^2)^k}.
$
Thus the kernel is locally integrable on $\R\times\Sn$. Moreover,
$
 e^{-sv}K(v,\theta,\omega)
 \leq Ce^{-(k-s)|v|}
$
for large $|v|$, uniformly in $\theta$ and $\omega$. 
Consequently,
\[
 \sup_{(t,\theta)\in\R\times\Sn}
 \int_\R\int_{\Sn}
 e^{-s(t-\tau)}K(t-\tau,\theta,\omega)
 \,\dd\omega\dd\tau<\infty
\]
and
\[
 \sup_{(\tau,\omega)\in\R\times\Sn}
 \int_\R\int_{\Sn}
 e^{-s(t-\tau)}K(t-\tau,\theta,\omega)
 \,\dd\theta\dd t<\infty.
\]
By Schur's test, $T_s$ is bounded on $L^2(\R\times\Sn)$.

\smallskip

We next diagonalize $T_s$ by Fourier transformation in $t$
and spherical harmonic decomposition on $\Sn$.
For each integer $\ell\geq0$, define
\begin{equation}\label{eq:mult}
 M_\ell(z)
 =
 2^{-\alpha}
 \frac{\Gamma((k+\ell+z)/2)\Gamma((k+\ell-z)/2)}
 {\Gamma((k+\alpha+\ell+z)/2)
  \Gamma((k+\alpha+\ell-z)/2)},
 \qquad |\operatorname{Re}z|<k.
\end{equation}
In particular, $M_0=M$. We claim that, for every spherical
harmonic $Y_\ell$ of degree $\ell$ and every $\xi\in\R$,
\begin{equation}\label{claim1}
  T_s\big(e^{i\xi\,\cdot}Y_\ell\big)(t,\theta)
 =
 M_\ell(s+i\xi)e^{i\xi t}Y_\ell(\theta).
\end{equation}
To establish this formula, we use the classical Fourier
transform of homogeneous distributions
\cite[Eq.~(1.3.3)]{Lemoine}. With the convention
$
 \widehat f(\zeta)=
 \int_{\RN}e^{-ix\cdot\zeta}f(x)\,\dd x,
$
we have
\begin{align*}
 &\widehat{|x|^{-q}Y_\ell(x/|x|)}(\zeta)
=
 (-i)^\ell 2^{N-q}\pi^{N/2}
 \frac{\Gamma((N+\ell-q)/2)}
 {\Gamma((q+\ell)/2)}
 |\zeta|^{q-N}Y_\ell(\zeta/|\zeta|)
\end{align*}
in the sense of tempered distributions for
$0<\operatorname{Re}q<N$.
Applying this identity with exponents $q$ and $q-\alpha$
and using $\widehat{I_\alpha}(\zeta)=|\zeta|^{-\alpha}$, we obtain, for $\alpha<\operatorname{Re}q<N$ and $x\neq0$,
\begin{equation}\label{eq:powers}
\begin{aligned}
 &\int_{\RN}I_\alpha(x-y)|y|^{-q}Y_\ell(y/|y|)
 \,\dd y
 =
 M_\ell\left(\frac{N+\alpha}{2}-q\right)
 |x|^{\alpha-q}Y_\ell(x/|x|).
\end{aligned}
\end{equation}
The convolution in \eqref{eq:powers} is absolutely convergent for $x\neq0$.
Take
$
 q=\frac{N+\alpha}{2}-s-i\xi. 
$
Since $0\leq s<k$, we have $\alpha<\operatorname{Re}q<N$.
Changing variables $y=e^\tau\omega$ in the definition of
$T_s$ and applying \eqref{eq:powers}, we obtain
\begin{align*}
 &T_s\big(e^{i\xi\,\cdot}Y_\ell\big)(t,\theta)
=
 e^{(k-s)t}
 \int_{\RN}I_\alpha(e^t\theta-y)
 |y|^{-q}Y_\ell(y/|y|)\,\dd y
=
 M_\ell(s+i\xi)e^{i\xi t}Y_\ell(\theta),
\end{align*}
which implies \eqref{claim1}.

For each $\ell\geq0$, let $\{Y_{\ell,j}\}_{j=1}^{d_\ell}$
be an orthonormal basis of spherical harmonics of degree $\ell$,
where $d_\ell$ denotes the dimension of the corresponding space.
For $F\in L^2(\R\times\Sn)$, let
\[
 F_{\ell,j}(t)
 =
 \int_{\Sn}F(t,\theta)
 \overline{Y_{\ell,j}(\theta)}\,\dd\theta
\]
be its spherical harmonic coefficients, and denote by
$\widehat F_{\ell,j}$ their unitary Fourier transforms in $t$.
By the completeness of the spherical harmonics and the density
of $C_c^\infty(\R)$ in $L^2(\R)$, we may choose a sequence
\[
 F_L(t,\theta)
 =
 \sum_{\ell=0}^{L}\sum_{j=1}^{d_\ell}
 F_{\ell,j}^{(L)}(t)Y_{\ell,j}(\theta),
\]
where $F_{\ell,j}^{(L)}\in C_c^\infty(\R)$, such that
\[
 F_L\longrightarrow F
 \quad\text{in }L^2(\R\times\Sn)
 \quad\text{as }L\to\infty.
\]
Using \eqref{claim1}, Fourier inversion and Fubini's theorem,
we obtain
\[
 \widehat{(T_sF_L)_{\ell,j}}(\xi)
 =
 M_\ell(s+i\xi)\widehat{(F_L)_{\ell,j}}(\xi).
\]
Letting $L\to\infty$ and using the boundedness of $T_s$
and Plancherel's theorem, we obtain
\[
 \widehat{(T_sF)_{\ell,j}}(\xi)
 =
 M_\ell(s+i\xi)\widehat F_{\ell,j}(\xi)
\]
for every $F\in L^2(\R\times\Sn)$, every $\ell,j$ and
almost every $\xi\in\R$.

\smallskip

We will show that
\begin{equation}\label{eq:mult-comparison}
 |M_\ell(s+i\xi)|
 \leq \frac{M(s)}{M(0)}M_\ell(i\xi)
 \qquad (\ell\geq0,\ \xi\in\R),
\end{equation}
with equality for $s>0$ if and only if $\ell=\xi=0$.
Indeed,
since $M_\ell$ is analytic and nonvanishing in the strip
$|\operatorname{Re}z|<k$, we may choose an analytic logarithm
$H_\ell(z)=\log M_\ell(z)$ that is real on $(-k,k)$.
Using the classical identity
\[
 (\log\Gamma)''(w)
 =
 \int_0^\infty\frac{r e^{-wr}}{1-e^{-r}}\,\dd r,
 \qquad \operatorname{Re}w>0,
\]
we deduce from \eqref{eq:mult} that
\begin{align*}
 H_\ell''(z)
 &=
 \frac14\int_0^\infty
 \frac{r e^{-(k+\ell)r/2}(1-e^{-\alpha r/2})}
 {1-e^{-r}}
 \big(e^{zr/2}+e^{-zr/2}\big)\,\dd r.
\end{align*}
Making the change of variables $r=2t$, we obtain
\begin{equation}\label{eq:Hsecond}
 H_\ell''(z)
 =
 2\int_0^\infty
 t e^{-(k+\ell)t}
 \frac{1-e^{-\alpha t}}{1-e^{-2t}}
 \cosh(zt)\,\dd t.
\end{equation}
The integral converges locally uniformly in the strip
$|\operatorname{Re}z|<k$.
Since $M_\ell(i\xi)>0$, then
$H_\ell(i\xi)\in\R$ and
$\operatorname{Re}H_\ell'(i\xi)=0$.
Hence,
\begin{align*}
 \log\frac{|M_\ell(s+i\xi)|}{M_\ell(i\xi)}
 &=
 \operatorname{Re}\big(H_\ell(s+i\xi)-H_\ell(i\xi)\big)
 =
 \int_0^s(s-\sigma)
 \operatorname{Re}H_\ell''(\sigma+i\xi)\,\dd\sigma.
\end{align*}
Substituting \eqref{eq:Hsecond} into the above identity and
using
\[
 \int_0^s(s-\sigma)\cosh(\sigma t)\,\dd\sigma
 =
 \frac{\cosh(st)-1}{t^2},
\]
we arrive at
\begin{align*}
 &\log\frac{|M_\ell(s+i\xi)|}{M_\ell(i\xi)}
 =
 2\int_0^\infty
 \frac{\cosh(st)-1}{t}e^{-(k+\ell)t}
 \frac{1-e^{-\alpha t}}{1-e^{-2t}}
 \cos(\xi t)\,\dd t.
\end{align*}
Subtracting this identity from the corresponding identity with
$\ell=\xi=0$, we obtain
\begin{align}\label{log1}
 &\log\frac{M(s)M_\ell(i\xi)}
 {M(0)|M_\ell(s+i\xi)|}
 =
 2\int_0^\infty
 \frac{\cosh(st)-1}{t}e^{-kt}
 \frac{1-e^{-\alpha t}}{1-e^{-2t}}
 \big(1-e^{-\ell t}\cos(\xi t)\big)\,\dd t
 \geq0.
\end{align}
This proves \eqref{eq:mult-comparison}.
For $s>0$, the integral in \eqref{log1} vanishes if and only if
$\ell=\xi=0$.

\smallskip
Define $G_{\ell,j}$ and $\widehat G_{\ell,j}$ in the same
way as $F_{\ell,j}$ and $\widehat F_{\ell,j}$.
By Plancherel's theorem, \eqref{eq:mult-comparison}
and the Cauchy--Schwarz inequality, we obtain
\begin{align*}
 |\langle F,T_sG\rangle|
 &\leq
 \sum_{\ell,j}\int_\R |M_\ell(s+i\xi)|
 |\widehat F_{\ell,j}(\xi)|
 |\widehat G_{\ell,j}(\xi)|\,\dd\xi\\
 &\leq
 \frac{M(s)}{M(0)}
 \sum_{\ell,j}\int_\R M_\ell(i\xi)
 |\widehat F_{\ell,j}(\xi)|
 |\widehat G_{\ell,j}(\xi)|\,\dd\xi\\
 &\leq
 \frac{M(s)}{M(0)}
 \langle F,T_0F\rangle^{1/2}
 \langle G,T_0G\rangle^{1/2}.
\end{align*}
Returning to the original variables and cancelling  $c_{N,\alpha}$ gives \eqref{eq:bilinear}.

Since $M_\ell(i\xi)>0$, we have
$\langle F,T_0F\rangle>0$ whenever $F\neq0$.
For $s>0$, equality in the second inequality above forces
$|\widehat F_{\ell,j}(\xi)||\widehat G_{\ell,j}(\xi)|=0$
for every $\ell,j$ and almost every $\xi$, since the exceptional
frequency $\ell=\xi=0$ has measure zero.
The left-hand side would then vanish, whereas the right-hand
side is positive if both $F$ and $G$ are nonzero. This proves
the asserted strictness.

Taking $g=f$ yields \eqref{eq:comparison}.
For an arbitrary nonnegative measurable function $f$, apply
\eqref{eq:comparison} to
\[
 f_n(x)=\min\{f(x),n\}
 \mathbf{1}_{\{1/n\leq|x|\leq n\}}(x)
\]
and pass to the limit by monotone convergence.

\smallskip
For a fixed nonnegative, nonzero $\chi\in C_c^\infty(\R)$,
take $F_L(t,\theta)=\chi(t/L)$ with $L>0$.
The corresponding function
$f_L(x)=|x|^{-(N+\alpha)/2}\chi(\log|x|/L)$ for $x\neq0$,
which is nonnegative, radial, bounded and supported in a compact
annulus. For each fixed $v\in\R$,
\[
 \frac{\int_\R\chi(t/L)\chi((t-v)/L)\,\dd t}
 {\int_\R\chi(t/L)^2\,\dd t}
 \longrightarrow1
 \qquad\text{as }L\to\infty.
\]
By the Cauchy--Schwarz inequality, this quotient is bounded by one.
The kernel of $T_s$ has row integral $M(s)$, as follows from the
multiplier formula at $\ell=\xi=0$.
Dominated convergence thus gives
$\langle F_L,T_sF_L\rangle/\|F_L\|_2^2\to M(s)$,
and similarly at $s=0$. Consequently,
\[
 \frac{\langle F_L,T_sF_L\rangle}
 {\langle F_L,T_0F_L\rangle}
 \longrightarrow\frac{M(s)}{M(0)},
\]
which proves sharpness in \eqref{eq:comparison} and, by taking
$g=f=f_L$, in \eqref{eq:bilinear}.
\end{proof}

\begin{remark}\label{rem:herbst}
By the sharp Herbst inequality \cite[Theorem~A]{MVS}, we have
\begin{equation}\label{eq:SW}
 \iint_{\RN\times\RN}
 \frac{c_{N,\alpha}g(x)g(y)}
 {|x|^{\alpha/2}|x-y|^{N-\alpha}|y|^{\alpha/2}}
 \,\dd x\dd y
 \leq M(0)\int_{\RN}|g(x)|^2\,\dd x
\end{equation}
for any $g\in L^2(\RN;\R)$. We can also obtain the best
constant $M(0)$ from the above representation of the Fourier
multipliers by taking $s=0$ and $f=|x|^{-\alpha/2}g$.
\end{remark}

We now take $f(x)=|x|^{-s}|u(x)|^p$ in \eqref{eq:comparison}.
It follows that
\[
\begin{aligned}
 &\iint_{\RN\times\RN}
 \frac{|u(x)|^p|u(y)|^p}
 {|x|^s|x-y|^{N-\alpha}|y|^s}\dd x\dd y\\
 &\qquad\ge \frac{M(0)}{M(s)}
 \iint_{\RN\times\RN}
 \frac{|u(x)|^p|u(y)|^p}
 {|x|^{2s}|x-y|^{N-\alpha}}\dd x\dd y.
\end{aligned}
\]
Thus, for $\eta(x)=|x|^{-s}$, we obtain the desired lower bound
for the interaction term. In Section~\ref{sec:rigidity}, we
shall apply \eqref{eq:comparison} with $s=a$ and a suitable
cutoff function to obtain the sharp Joseph--Lundgren criterion.

\begin{remark}\label{rem:positive}
The following positivity property holds in any dimension.
Let $f$ be a bounded real-valued measurable function with
compact support. If $\|f\|_2>0$, then
\[
 \iint_{\RN\times\RN}
 \frac{c_{N,\alpha}f(x)f(y)}{|x-y|^{N-\alpha}}\dd x\dd y>0.
\]
In fact, by Plancherel's identity, the quadratic form with
kernel $e^{-t|x-y|^2}$ is strictly positive for every $t>0$.
Multiplying by $c_{N,\alpha}t^{(N-\alpha)/2-1}\dd t/\Gamma((N-\alpha)/2)$
and integrating over the positive half-line, we obtain the
desired inequality. Here the absolute convergence of the
integral allows us to apply Fubini's theorem. In particular,
the interaction term in \eqref{eq:stab} is nonnegative even
when the solution changes sign.
\end{remark}

\section{Energy estimates and the critical power}\label{sec:necessary}

In this section, we derive energy estimates and a Pohozaev identity to
treat the critical case and obtain a necessary condition for nontrivial
solutions. Here and in Section~\ref{sec:rigidity}, unless otherwise
stated, $u$ is a classical solution which has finite Morse index or is
stable outside a compact set. The constants in estimates at infinity may
depend on $u$ and the fixed cutoffs. For singular tests, we first remove
the truncation at a fixed center and scale. We specify which estimates
are uniform under rescaling.

\subsection{Tests on large balls and far from the origin}
We first justify the choice of test functions used below. Since $u\in C^2(\mathbb R^N)$, we deduce from \eqref{eq:tail} that
$I_\alpha*|u|^p\in L^\infty_{\rm loc}(\mathbb R^N)$. Hence, by Young's
inequality, for any ball $B\subset\mathbb R^N$ the quadratic form $Q_u$
is continuous on $H_0^1(B)$. By density, we may also take any function
in $H_0^1(B)$ as a test function in \eqref{eq:e}.

Denote the bilinear form associated with $Q_u$ by $Q_u(\varphi,\psi)$.
For any compactly supported Lipschitz function $\eta$, multiplying the
equation by $u\eta^2$ and integrating by parts, we obtain
\begin{equation}\label{eq:identity}
 \int|\nabla(u\eta)|^2
 =\int (I_\alpha*|u|^p)|u|^p\eta^2+\int u^2|\nabla\eta|^2 .
\end{equation}
Substituting this equality into the definition of the quadratic form, we
have
\begin{equation}\label{eq:cacc}
 \begin{aligned}
 &(p-2)\int (I_\alpha*|u|^p)|u|^p\eta^2\\
 &\quad+p\iint I_\alpha(x-y)|u(x)|^p|u(y)|^p\eta(x)\eta(y)\dd x\dd y
 =\int u^2|\nabla\eta|^2-Q_u[u\eta].
 \end{aligned}
\end{equation}

To apply this identity, we need a lower bound for the quadratic form.
Owing to the nonlocal term, even a test function supported far from the
origin may interact with the negative directions in a fixed ball. When
the test is prescribed on this ball, a bounded error suffices. For tests
supported outside a large ball, we need the error to be small compared
with the interaction energy, especially for $p=2$.

\pagebreak[3]
\begin{samepage}
\begin{lemma}\label{lem:project}
There exists $R_0\ge1$ such that the following assertions hold.
\begin{enumerate}
\item Let $0\le\eta\le1$ with $\eta=1$ in $B_{2R_0}$. Then $Q_u[u\eta]\ge-C$.
For any fixed $0<s<(N-2)/2$, this estimate also holds for
$\eta(x)=|x|^{-s}\chi(x/L)$, $L\ge2R_0$, where $\chi$ is a fixed smooth
function equal to one in $B_1$ and vanishing outside $B_2$, with
$0\le\chi\le1$.
\item Suppose that $\eta\ge0$ is supported outside $B_L$, where $L\ge2R_0$.
Then
\begin{align}
 Q_u[u\eta]&\ge-C\left(\int_{|x|>L}|x|^{\alpha-N}|u|^p\eta\right)^2
 \notag\\
 &\ge-C L^{\alpha-N}\iint I_\alpha(x-y)
 |u(x)|^p|u(y)|^p\eta(x)\eta(y)\dd x\dd y.
 \label{eq:rank}
\end{align}
\end{enumerate}
Here the cutoffs have compact support and are Lipschitz except for the
singular factors specified above. In the second assertion we may also
allow a factor $|x-y|^{-s}$ with $0<s<(N-2)/2$ fixed.
\end{lemma}
\end{samepage}

\begin{proof}
Suppose first that the Morse index is $m<\infty$. Choose a basis
$e_1,\ldots,e_m$ of a maximal negative subspace with supports in
$B_{R_0}$ and $Q_u(e_i,e_j)=-\delta_{ij}$. For any $\psi\in C_c^1(\RN)$,
the function $\psi+\sum_iQ_u(\psi,e_i)e_i$ is orthogonal to this
subspace with respect to $Q_u$. By maximality the quadratic form is
nonnegative on this function. Expanding, we obtain
\begin{equation}\label{eq:proj}
 Q_u[\psi]\ge-\sum_{i=1}^m |Q_u(\psi,e_i)|^2.
\end{equation}
By continuity on a ball containing all the supports, \eqref{eq:proj}
holds for compactly supported $H^1$ functions. For the first assertion,
we take $\psi=u\eta$. Since the test is fixed on $B_{2R_0}$, the part of
each pairing involving only this ball is bounded by local $H^1$
continuity. The remaining part is bounded by a constant times
$\int_{|x|>2R_0}|x|^{\alpha-N}|u|^p$, which is finite by
\eqref{eq:tail}. In the second case the supports are disjoint. Thus only
the nonlocal term remains, and we have
\[
 Q_u(u\eta,e_i)=-p\iint I_\alpha(x-z)|u(x)|^p\eta(x)
 |u(z)|^{p-2}u(z)e_i(z)\dd x\dd z.
\]
Observing that $|x-z|\ge|x|/2$ for $|x|>L$ and $z\in\supp e_i$, we
deduce from \eqref{eq:proj} the first inequality in \eqref{eq:rank}.

Suppose next that the solution is stable outside $B_{R_0}$. The second
assertion follows directly from stability. For the first, choose a
smooth cutoff $\xi$ supported in $B_{2R_0}$ and equal to one near
$\overline B_{R_0}$. Expanding $Q_u[\psi-\xi\psi]\ge0$, we need only
bound the mixed term since $\xi\psi$ is fixed. As above,
$Q_u(\psi,\xi\psi)$ is uniformly bounded since $\supp\xi$ has positive
distance from the complement of $B_{2R_0}$.

For a cutoff with a pole at $y$, fix the pole and the outer cutoff and
let $\eta_\varepsilon(x)=\eta(x)(1-\chi((x-y)/\varepsilon))$. A direct
calculation shows that the squared $H^1$ norm of
$u(\eta-\eta_\varepsilon)$ is $O(\varepsilon^{N-2-2s})$ for fixed
$s<(N-2)/2$. Hence all the above pairings are justified by continuity.
In particular, the original test in the first assertion is fixed in
$B_{2R_0}$ for all $L\ge2R_0$.

It remains to prove the second inequality. Let $f=|u|^p\eta\ge0$. If
both variables belong to the annulus $2^jL<|x|<2^{j+1}L$, $j\ge0$, then
the kernel is bounded from below by $c(2^jL)^{\alpha-N}$. Restricting
the double integral to pairs of points in this annulus, we obtain
\[
\begin{aligned}
 &\int_{2^jL<|x|<2^{j+1}L}|x|^{\alpha-N}f(x)\dd x\\
 &\qquad\le C(2^jL)^{(\alpha-N)/2}
 \left(\iint I_\alpha(x-y)f(x)f(y)\dd x\dd y\right)^{1/2}.
\end{aligned}
\]
Summing these inequalities over the annuli and using the convergence of
the resulting geometric series, we complete the proof.
\end{proof}

\begin{proposition}[The exterior constant]\label{prop:essential}
Assume that $N>2$ and let $u$ be a classical solution. If $u$ has finite
Morse index, then for all sufficiently large $R$ we have
\begin{equation}\label{eq:extupper}
 \Lambda_R(u)\le
 \left(1-C\int_{|x|>R}|x|^{\alpha-N}|u(x)|^p\dd x\right)^{-1}.
\end{equation}
Moreover, if $\Lambda_\infty(u)<1$, then $u$ has finite Morse index and
is stable outside a compact set. More generally, whenever
$\Lambda_\infty(u)<\infty$, the quadratic form $\mathcal B_u$ induces a
bounded positive operator on the completion of $C_c^1(\RN)$ with respect
to the gradient norm, and the essential norm of this operator equals
$\Lambda_\infty(u)$.
\end{proposition}

\begin{proof}
Suppose first that $u\ne0$ has finite Morse index. We use the basis
chosen in the proof of \eqref{eq:proj}. For $R$ sufficiently large and
$\psi$ supported outside $\overline B_R$, it follows from the separation
of the supports and the Cauchy--Schwarz inequality that
\begin{align*}
 |Q_u(\psi,e_i)|^2
 &\le C\left(\int_{|x|>R}|x|^{\alpha-N}|u|^{p-1}|\psi|\right)^2\\
 &\le C\left(\int_{|x|>R}|x|^{\alpha-N}|u|^p\right)
        \int_{|x|>R}|x|^{\alpha-N}|u|^{p-2}\psi^2 .
\end{align*}
On the other hand, restricting the integral defining the Riesz potential
to a fixed ball on which $\int|u|^p>0$, we obtain
$(I_\alpha*|u|^p)(x)\ge c|x|^{\alpha-N}$ for $|x|$ sufficiently large.
Hence the last integral is bounded by $C\mathcal B_u[\psi]$ in view of
Remark~\ref{rem:positive}. Summing the above inequalities and using
\eqref{eq:proj}, we have
\[
 \left(1-C\int_{|x|>R}|x|^{\alpha-N}|u(x)|^p\dd x\right)
 \mathcal B_u[\psi]\le\int|\nabla\psi|^2 .
\]
By \eqref{eq:tail}, the coefficient on the left tends to one. Taking the
supremum over the exterior test functions yields \eqref{eq:extupper}.
For $u=0$ the assertion is clear.

Next, suppose that $\Lambda_R(u)<\infty$ for some $R$. Choose a smooth
function $0\le\xi\le1$ vanishing near $\overline B_R$ and equal to one
outside $B_{2R}$. Applying the Cauchy--Schwarz inequality for the
nonnegative form $\mathcal B_u$ to the decomposition
$\varphi=\xi\varphi+(1-\xi)\varphi$, we can estimate the two terms
separately. In fact, $\mathcal B_u[(1-\xi)\varphi]\le C_R\int_{B_{2R}}\varphi^2$ by local boundedness and the integrability of
the kernel on bounded sets. Thus, for any $\varepsilon>0$, we obtain
\begin{align}
 \mathcal B_u[\varphi]
 &\le(1+\varepsilon)\Lambda_R(u)\int|\nabla(\xi\varphi)|^2
       +C_{R,\varepsilon}\int_{B_{2R}}\varphi^2\notag\\
 &\le(1+\varepsilon)^2\Lambda_R(u)\int|\nabla\varphi|^2
       +C_{R,\varepsilon}\int_{B_{2R}}\varphi^2 .
 \label{eq:localcompact}
\end{align}
By the Sobolev inequality the form is bounded on the above completion.
Denote the corresponding operator by $T$. The local Rellich theorem
implies that the last integral defines a compact form. If
$\Lambda_\infty(u)<1$, choose $R$ sufficiently large and then
$\varepsilon$ sufficiently small so that the coefficient of the
Dirichlet integral is strictly less than one. On the orthogonal
complement of a suitable finite-dimensional subspace, the compact term
is bounded by the Dirichlet integral multiplied by the difference
between one and this coefficient. Hence $Q_u$ is nonnegative on this
complement, which proves that the Morse index is finite. Stability
outside a compact set follows from $\Lambda_R(u)<1$.

Finally, let $\delta>0$ and denote by $P$ the orthogonal projection onto
the sum of the eigenspaces of the compact operator in
\eqref{eq:localcompact} corresponding to eigenvalues greater than
$\delta$. Then $P$ and $T-(I-P)T(I-P)$ have finite rank. Since the form
is nonnegative, we obtain
\[
 \|(I-P)T(I-P)\|\le(1+\varepsilon)^2\Lambda_R(u)+\delta.
\]
Letting $\delta,\varepsilon$ go to zero and then $R$ go to infinity
gives the desired upper bound for the essential norm. Conversely, choose
$\varphi_j$ of unit gradient norm supported outside $\overline B_j$ such
that $\mathcal B_u[\varphi_j]\ge\Lambda_j(u)-1/j$ for all large $j$. By
density of compactly supported functions this sequence converges weakly
to zero. For any compact operator $K$ we thus have $K\varphi_j\to0$
strongly. Using the gradient inner product, we obtain
\[
 \|T-K\|\ge\limsup_{j\to\infty}
 |\langle(T-K)\varphi_j,\varphi_j\rangle|=\Lambda_\infty(u).
\]
\end{proof}

The estimate \eqref{eq:extupper} gives an upper bound for the exterior
stability constant. To derive the following energy estimates, we need
the more precise bound in \eqref{eq:rank}. Indeed,
for $p=2$ the first term on the left-hand side of \eqref{eq:cacc}
vanishes, and the error can be absorbed by the remaining double
integral.

\begin{lemma}\label{lem:growth}
There exists a sufficiently large ball centered at the origin such that,
for any ball $B_r(y)$ with $B_{2r}(y)$ contained in its exterior, we
have
\begin{equation}\label{eq:mass}
 \int_{B_r(y)}|u|^p\le Cr^{N-p\beta},\qquad
 \int_{B_r(y)}u^2\le Cr^{N-2\beta}.
\end{equation}
Moreover, if $N-2-2\beta>0$, these estimates hold for all balls with
a uniform constant. If $N-2-2\beta\le0$, then
\begin{equation}\label{eq:boundedmean}
 \sup_{r\ge1}r^{-2}\int_{B_r}u^2<\infty .
\end{equation}
\end{lemma}
\begin{proof}
Let the cutoff be nonnegative and supported outside $B_L$. By
\eqref{eq:rank}, the error is bounded by $CL^{\alpha-N}$ times the
double integral in \eqref{eq:cacc}. Taking $L$ so large that
$CL^{\alpha-N}\le p/2$, we absorb this error into the double integral.
Since the first term on the left-hand side of \eqref{eq:cacc} is
nonnegative, it follows that
\begin{equation}\label{eq:exterior}
 \frac p2\iint I_\alpha(x-y)|u(x)|^p|u(y)|^p\eta(x)\eta(y)\dd x\dd y
 \le\int u^2|\nabla\eta|^2.
\end{equation}
We now choose $\eta=\chi((x-y)/r)^2$. For two points in $B_{2r}(y)$ the
kernel is bounded from below by $cr^{\alpha-N}$. Denoting $X=\int |u|^p\eta$, we obtain by H\"older's inequality
\[
 cr^{\alpha-N}X^2\le Cr^{-2}\int_{B_{2r}(y)}u^2\eta
 \le Cr^{N(1-2/p)-2}X^{2/p},
\]
where we have used $\eta\le\eta^{2/p}$. Consequently, $X^{2-2/p}\le C r^{2N-2N/p-2-\alpha}$, that is, $X\le Cr^{N-p\beta}$. Applying
H\"older's inequality once more, we obtain the $L^2$ estimate in
\eqref{eq:mass}.
For $y=0$ and $r\ge2R_0$, we apply the first assertion of
Lemma~\ref{lem:project} to the same cutoff. In this case an additional
constant occurs on the right-hand side. Putting $Y=r^{\alpha-N}X^2$, we
obtain
\[
 Y\le C+C r^{N-2-(N+\alpha)/p}Y^{1/p}.
\]
The exponent of $r$ is $(1-1/p)(N-2-2\beta)$. If $N-2-2\beta\le0$, then
$Y$ is bounded and the preceding H\"older estimate gives a uniform bound
for $r^{-2}\int_{B_r}u^2$. Otherwise, applying Young's inequality with
exponents $p$ and $p/(p-1)$, we get $Y\le C r^{N-2-2\beta}$, which
yields \eqref{eq:mass} for balls centered at the origin. In this case
$N-p\beta>0$ and $N-2\beta>0$. Any ball whose double meets the fixed
ball is contained in $B_{Cr}$ for $r\ge1$. For $r<1$ all such balls lie
in a fixed compact set on which $u$ is bounded. This proves the lemma.
\end{proof}

\subsection{A localized Pohozaev identity}

\begin{lemma}\label{lem:poho}
Suppose that \eqref{eq:boundedmean} holds. Then both the Dirichlet
energy and the interaction energy of $u$ are finite. Moreover, either
$u=0$, or $N>2$ and $p=(N+\alpha)/(N-2)$. In the latter case the two
energies coincide.
\end{lemma}
\begin{proof}
We first prove the finiteness of the interaction energy. In
\eqref{eq:cacc} we choose $\eta=\chi(x/r)$. By \eqref{eq:boundedmean}
and Lemma~\ref{lem:project}, the right-hand side is uniformly bounded.
Applying Fatou's lemma on $\RN\times\RN$, we obtain
\[
 \iint I_\alpha(x-y)|u(x)|^p|u(y)|^p\dd x\dd y<\infty
\]
also for $p=2$. Substituting this estimate into \eqref{eq:identity}, we
obtain a bound for $\int_{B_r}|\nabla u|^2$ independent of $r$. Hence
the Dirichlet energy is finite as well.

We next derive a Pohozaev identity. For any compactly supported $C^1$
vector field $X$, multiplying \eqref{eq:e} by $X\cdot\nabla u$ and
integrating by parts, we obtain
\begin{equation}\label{eq:poho}
 \begin{aligned}
 &\int\left(\sum_{i,j=1}^N\partial_i X_j\,\partial_i u\,\partial_j u
           -\tfrac12\operatorname{div}X\,|\nabla u|^2\right)\\
 &=-\frac1p\int \operatorname{div}X\,(I_\alpha*|u|^p)|u|^p\\
 &\quad+\frac{N-\alpha}{2p}\iint
 I_\alpha(x-y)|u(x)|^p|u(y)|^p
 \frac{(X(x)-X(y))\cdot(x-y)}{|x-y|^2}\dd x\dd y .
 \end{aligned}
\end{equation}
To justify the differentiation of the kernel, we follow the
regularization argument in \cite[proof of Proposition~2.2, Step~1]{GNTW}. More precisely, in the integral $p^{-1}\int (I_\alpha*|u|^p) X\cdot\nabla(|u|^p)$ we replace the Riesz kernel by
$I_{\alpha,\varepsilon}(z)=c_{N,\alpha}
(\varepsilon^2+|z|^2)^{(\alpha-N)/2}$. We then integrate by parts and
use the identity
\[
 \nabla I_{\alpha,\varepsilon}(z)
 =-(N-\alpha) I_{\alpha,\varepsilon}(z)
                   \frac{z}{\varepsilon^2+|z|^2}.
\]
For fixed $\varepsilon>0$ the gradient is bounded in absolute value by
$C_\varepsilon I_\alpha(z)$. Thus we may interchange $x$ and $y$ and
take the average of the two expressions. This gives the factor $1/2$ in
the last term of \eqref{eq:poho}, with denominator
$\varepsilon^2+|x-y|^2$. Since the difference quotient is bounded by
$\|\nabla X\|_\infty$ and the interaction energy is finite, dominated
convergence applies even for $\alpha\le1$.

Now we choose $X(x)=x\chi(x/r)$. Since its derivative is uniformly
bounded and converges pointwise to the identity matrix, passing to the
limit in the preceding identity yields
\begin{equation}\label{eq:globalpoho}
 \frac{N-2}{2}\int|\nabla u|^2
 =\frac{N+\alpha}{2p}\iint I_\alpha(x-y)|u(x)|^p|u(y)|^p\dd x\dd y .
\end{equation}
It follows that $u=0$ whenever $N\le2$. For $N>2$, we apply the Sobolev
inequality to $u\chi(x/r)$ and use \eqref{eq:identity} to obtain $u\in L^{2N/(N-2)}$. Thus, by H\"older's inequality,
\[
 r^{-2}\int_{r<|x|<2r}u^2
 \le C\left(\int_{|x|>r}|u|^{2N/(N-2)}\right)^{(N-2)/N}\to0 .
\]
This, together with the finiteness of the Dirichlet energy, implies that
$\nabla(u\chi(\cdot/r))\to\nabla u$ in $L^2$. Letting the radius go to
infinity in \eqref{eq:identity}, we conclude that the two energies are
equal. Comparing this equality with \eqref{eq:globalpoho}, we complete
the proof.
\end{proof}

\subsection{The critical case}

Let $N>2$ and $p=(N+\alpha)/(N-2)\ge2$. By Lemmas~\ref{lem:growth}
and~\ref{lem:poho}, either finite Morse index or stability outside a
compact set implies finite energy. Conversely, suppose that the two
energies are finite. We first show that $u\in L^{2N/(N-2)}$. By the
Sobolev--Poincar\'e inequality on $B_r$, the $L^{2N/(N-2)}$ norm of the
difference between $u$ and its mean is bounded by $C\|\nabla u\|_2$
uniformly in $r$. Restricting to $B_1$ shows that the means are bounded
for $r\ge1$. Along a sequence $r\to\infty$, they converge to some $c$,
and Fatou's lemma gives $u-c\in L^{2N/(N-2)}$. If $c\ne0$, the set on
which $|u|<|c|/2$ has finite measure. Hence its complement has infinite
measure with respect to $(1+|x|)^{\alpha-N}\dd x$, contradicting
\eqref{eq:tail}. Thus $c=0$. By the Hardy--Littlewood--Sobolev
inequality \cite{Lieb} and H\"older's inequality, we obtain
\[
 I_\alpha*|u|^p\in L^{2N/(N-\alpha)},\qquad
 (I_\alpha*|u|^p)|u|^{p-2}\in L^{N/2}.
\]
When $p=2$, the two assertions coincide. By symmetry and the elementary
inequality $2|ab|\le a^2+b^2$, we obtain
\[
 \mathcal B_u[\varphi]\le(2p-1)
     \int (I_\alpha*|u|^p)|u|^{p-2}\varphi^2 .
\]
Indeed, the absolute value of the product in the double integral is
bounded by the arithmetic mean of $|u(x)|^{p-2}\varphi(x)^2|u(y)|^p$ and
the expression obtained by interchanging the two variables. Applying
H\"older's inequality and then the Sobolev inequality to exterior test
functions, we deduce that
\[
 \Lambda_r(u)\le C\|(I_\alpha*|u|^p)|u|^{p-2}\|_{L^{N/2}(\RN\setminus B_r)}
                   \longrightarrow0.
\]
In view of Proposition~\ref{prop:essential}, the solution has finite
Morse index and is stable outside a compact set. This proves the
equivalence of the three conditions at the critical exponent.

\smallskip
\noindent\textit{A solution of Morse index one.}
We now construct such a solution at the critical exponent. Let
\[
  U_c(x)=C(1+|x|^2)^{-(N-2)/2},\qquad
 C^{2p-2}=N(N-2)2^\alpha
 \frac{\Gamma((N+\alpha)/2)}{\Gamma((N-\alpha)/2)} .
\]
To verify that this function solves the equation, we first use
stereographic projection to obtain
\[
 I_\alpha*(1+|\cdot|^2)^{-(N+\alpha)/2}
 =\frac{\Gamma((N-\alpha)/2)}{2^\alpha\Gamma((N+\alpha)/2)}
     (1+|x|^2)^{-(N-\alpha)/2}.
\]
In fact, the chordal distance and the surface element are
$2|x-y|/\sqrt{(1+|x|^2)(1+|y|^2)}$ and $(2/(1+|y|^2))^N\dd y$ on the
unit sphere in $\R^{N+1}$. By rotational invariance, the integral on the
sphere is constant. Evaluating it at the origin in Euclidean coordinates
by the beta integral gives the formula. Direct differentiation now
yields \eqref{eq:e}, and the decay implies finite energy and
\eqref{eq:tail}.

Since equality holds in both the sharp Sobolev and
Hardy--Littlewood--Sobolev inequalities \cite{Lieb,Talenti}, we see that
$U_c$ minimizes
\[
 \frac{\int|\nabla v|^2}
 {\left(\iint I_\alpha(x-y)|v(x)|^p|v(y)|^p\dd x\dd y\right)^{1/p}} .
\]
If $\int\nabla U_c\cdot\nabla\varphi=0$, the first variations of the
numerator and the denominator at $U_c$ both vanish by the equation. By
direct calculation, we also have
\[
\begin{aligned}
 &\left.\frac{\mathrm d^2}{\mathrm d t^2}\right|_{t=0}
 \iint I_\alpha(x-y)|U_c(x)+t\varphi(x)|^p
            |U_c(y)+t\varphi(y)|^p\dd x\dd y\\
 &\qquad=2p\,\mathcal B_{U_c}[\varphi].
\end{aligned}
\]
Recalling that
\[
 \iint I_\alpha(x-y)U_c(x)^p U_c(y)^p\dd x\dd y=\int|\nabla U_c|^2,
\]
we find that the second variation of the quotient in the above direction
is
\[
 2\left(\int|\nabla U_c|^2\right)^{-1/p}Q_{U_c}[\varphi]\ge0.
\]
Therefore $Q_{U_c}$ is nonnegative on a subspace of codimension one,
which implies that the Morse index of $U_c$ is at most one. To prove the
reverse inequality, we show that any nontrivial solution $u$ of finite
energy at the critical exponent has a negative direction. Indeed, taking
$\eta=\chi(x/r)$ in \eqref{eq:cacc} and passing to the limit, we have
\[
 Q_u[u\chi(\cdot/r)]\longrightarrow
 -(2p-2)\iint I_\alpha(x-y)|u(x)|^p|u(y)|^p\dd x\dd y<0.
\]
Here we have used $u\in L^{2N/(N-2)}$ to show that the integral
involving the gradient of the cutoff tends to zero, as in the preceding
proof. Thus the positive solution constructed above has Morse index one.
The same argument excludes any nontrivial stable solution at the
critical exponent.

\subsection{The obstruction at infinity}

\begin{lemma}\label{lem:tail}
Assume that $p\beta\le\alpha$. Then any classical solution which has
finite Morse index or is stable outside a compact set is identically
zero.
\end{lemma}
\begin{proof}
We first observe that $p>2$ and $\alpha(p-2)/p\ge2$. Let
$m(r)=|B_r|^{-1}\int_{B_r}u^2$. We deduce from \eqref{eq:tail} that
\[
 r^{\alpha-N}\int_{B_r}|u|^p\longrightarrow0,\qquad
 r^{2\alpha/p}m(r)\longrightarrow0 .
\]
Indeed, the integral over a fixed ball tends to zero after
normalization, and the remainder is bounded by the weighted tail, which
can be made arbitrarily small. The second limit follows by H\"older's
inequality. Similarly, integrating the kernel over the ball first, we
obtain
\begin{equation}\label{eq:Vmean}
 \frac1{|B_r|}\int_{B_r}(I_\alpha*|u|^p)(x)\dd x
 \le C r^{\alpha-N}\int_{B_{2r}}|u|^p
    + C\int_{|y|>2r}|y|^{\alpha-N}|u(y)|^p\dd y
 \longrightarrow0 .
\end{equation}

We claim that \eqref{eq:boundedmean} holds. Otherwise, there exists a
sequence $s_j\to\infty$ such that $s_j^{N-2}m(s_j)\to\infty$. Choose
$r_j\ge s_j$ at which $r^{2\alpha/p}m(r)$ attains its maximum on
$[s_j,\infty)$. Such a point exists since the function is continuous,
takes a positive value and tends to zero at infinity. By the choice of
the maximum and the fact that $N-2-2\alpha/p\ge N-\alpha>0$, we have
$r_j^{N-2}m(r_j)\ge s_j^{N-2}m(s_j)\to\infty$. We now define
\[
 \begin{aligned}
 v_j(x)&=\frac{u(r_jx)}{\sqrt{m(r_j)}},\\
 W_j(x)&=r_j^2 m(r_j)^{(p-2)/2}(I_\alpha*|u|^p)(r_jx).
\end{aligned}
\]
By rescaling, we have $-\Delta v_j=W_j|v_j|^{p-2}v_j$. Moreover, the
normalization and the choice of the maximizing radius imply that
\begin{equation}\label{eq:means}
 \frac1{|B_1|}\int_{B_1}v_j^2=1,\qquad
 \frac1{|B_L|}\int_{B_L}v_j^2\le L^{-2\alpha/p}
 \quad (L\ge1).
\end{equation}
To estimate the coefficient in the rescaled equation, we observe that
\[
 r_j^2m(r_j)^{(p-2)/2}
 =\big(r_j^{2\alpha/p}m(r_j)\big)^{(p-2)/2}
 r_j^{2-\alpha(p-2)/p}\longrightarrow0 .
\]
In the limiting case $p\beta=\alpha$, the exponent of the last factor
vanishes, while the first factor still tends to zero. Combining this
observation with \eqref{eq:Vmean}, we obtain $W_j\to0$ in
$L^1_{\mathrm{loc}}$.

To obtain a local energy estimate, fix $L\ge1$ and set
$\eta(x)=\chi(x/L)$. Applying \eqref{eq:cacc} to $u$ with the cutoff
$\eta(x/r_j)$, dividing by $r_j^{N-2}m(r_j)$ and using
Lemma~\ref{lem:project}, we get
\[
 (p-2)\int W_j |v_j|^p\eta^2
 \le\int v_j^2|\nabla\eta|^2+
 \frac C{r_j^{N-2}m(r_j)} .
\]
Hence, by \eqref{eq:means}, the integral $\int_{B_L}W_j|v_j|^p$ is
uniformly bounded. It follows from the identity
$\int|\nabla(v_j\eta)|^2=\int W_j|v_j|^p\eta^2+\int v_j^2|\nabla\eta|^2$
that the rescaled functions are locally bounded in $H^1$. Furthermore,
by H\"older's inequality,
\[
 \int_{B_L}W_j|v_j|^{p-1}
 \le\left(\int_{B_L}W_j|v_j|^p\right)^{(p-1)/p}
      \left(\int_{B_L}W_j\right)^{1/p}\longrightarrow0 .
\]
By local compactness a subsequence converges strongly in
$L^2_{\mathrm{loc}}$. The last estimate shows that the limit is harmonic
in the whole space. Hence its square is subharmonic, and the averages
over concentric balls are nondecreasing. By \eqref{eq:means}, however,
the average is one on the unit ball and strictly less than one on every
larger ball. This contradiction proves \eqref{eq:boundedmean}. As the
critical exponent would give $p\beta=(N+\alpha)/2>\alpha$, we deduce
from Lemma~\ref{lem:poho} that $u=0$.
\end{proof}

\section{The sharp lower bound and rigidity at infinity}\label{sec:rigidity}

Let $u$ be a nontrivial supercritical solution of either class in
Section~\ref{sec:necessary}. Then $N>2$ and $0<a<k$ by supercriticality
and Lemma~\ref{lem:tail}. Moreover, $\Lambda_\infty(u)\le1$ follows from
\eqref{eq:extupper} or directly from stability outside a compact set.

Let $0<\lambda\le\kappa$ be such that $\lambda=1$ or
$\Lambda_R(u)\le\lambda$ for some $R$. Our purpose is to rule out the
case $\lambda<\kappa$ and to prove that $\lambda=\kappa$ implies
\eqref{eq:limit}. In this way we do not need to assume that the limit in
the definition of $\Lambda_\infty(u)$ is attained at a finite radius.

\subsection{The localized Hardy remainder}

We shall estimate the rescaled function $v(x)=r^\beta u(y+rx)$ in two
cases. The first concerns the behavior of the solution at infinity,
while the second will be used to exclude concentration on smaller
scales. More precisely, we consider
\begin{equation}\label{eq:regimes}
 y=0,\quad r\to\infty
 \qquad\text{or}\qquad
 |y|\to\infty,\quad r/|y|\to0 .
\end{equation}
Since the powers of the radius in \eqref{eq:mass} agree with the scaling
of the equation, these estimates hold for $v$ with the same constant.
Summing over dyadic annuli, we obtain, for any $L>0$,
\begin{equation}\label{eq:uniformtail}
 \int_{|x|>L}|x|^{\alpha-N}|v|^p\le C L^{\alpha-p\beta},
 \qquad
 \int_{B_L}|x|^{-2a}|v|^p\le C L^{p\beta-\alpha}.
\end{equation}
Here $N-p\beta-2a=p\beta-\alpha>0$. We may also apply
\eqref{eq:exterior} to $v$ on each fixed compact annulus for all large
indices, since its image under $x\mapsto y+rx$ eventually lies outside
any prescribed ball in either case. In particular, setting $\mathcal A=\{1/4<|x|<8\}$, we obtain
\begin{equation}\label{eq:shell}
 \left(\int_{1<|x|<2}|v|^p\right)^2\le C\int_{\mathcal A}v^2 ,
\end{equation}
where we have taken a cutoff equal to one on $1\le|x|\le2$ and used the
lower bound for the kernel on this annulus. The same argument applies to
any fixed dilation of the annulus, with a constant depending on the
dilation.

\begin{lemma}\label{lem:cutoff}
For any sequence satisfying either of the conditions in
\eqref{eq:regimes}, we have, for all sufficiently large indices,
\begin{equation}\label{eq:cutoff}
 \begin{aligned}
 &(p-1+pR(a)-\lambda)
  \int_{B_1}|x|^{2-N}|\nabla(|x|^\beta v)|^2
 +(\kappa-\lambda)h^2\int_{B_1}|x|^{-2a-2}v^2\\
 &\qquad\le C\int_{\mathcal A}v^2
     +C\int_{|x|>1}|x|^{\alpha-N}|v|^p+\delta(y,r).
 \end{aligned}
\end{equation}
Here $\delta(y,r)$ is a nonnegative error term. In the first case
$\delta(0,r)$ is bounded as $r\to\infty$, whereas in the second case
$\delta(y,r)\to0$. Moreover, if $\Lambda(u)\le\lambda$, we may take
$\delta=0$ in both cases. The first two terms on the right-hand side are
uniformly bounded and converge to zero whenever $v$ converges to zero in
$L^2$ on compact annuli.
\end{lemma}

\begin{proof}
We divide the proof into three steps.

\smallskip
\noindent\textit{Step 1. An estimate for the quadratic form.} Let
$\eta(x)=|x|^{-a}\chi(x)$, where $\chi$ is as in
Lemma~\ref{lem:project}. The function $v\eta$ belongs to $H^1$ since
$a<h$. We claim that
\begin{equation}\label{eq:defect}
 \mathcal B_v[v\eta]\le
 \lambda\int|\nabla(v\eta)|^2+\delta(y,r).
\end{equation}
If $\Lambda(u)\le\lambda$, the claim follows immediately by scaling and
density. To prove it in the remaining cases, let
\[
 \psi(z)=u(z)|z-y|^{-a}\chi((z-y)/r).
\]
Noting that $a+\beta=(N-2)/2$ and making the change of variables
$z=y+rx$, we obtain
\[
 \lambda\int|\nabla(v\eta)|^2-\mathcal B_v[v\eta]
       =\lambda\int|\nabla\psi|^2-\mathcal B_u[\psi].
\]
Assume first that $\Lambda_R(u)\le\lambda$. In the second case $\psi$ is
eventually supported outside $\overline B_R$, so there is no error. For
$y=0$, apply the cutoff argument of Lemma~\ref{lem:project} to
$\lambda\int|\nabla\psi|^2-\mathcal B_u[\psi]$. Cutting off the test in
a fixed neighborhood of $\overline B_R$ changes this form by a bounded
amount. Indeed, the test is fixed there for large $r$ and its
interaction with the distant part is bounded by \eqref{eq:tail}.

Suppose next that $\lambda=1$ and the Morse index is finite. By the
first assertion of Lemma~\ref{lem:project}, the claim holds for $y=0$.
In the second case, $\psi$ is supported outside $B_{|y|/2}$ for $|y|$
sufficiently large. Thus the first inequality in \eqref{eq:rank} bounds
the error by
\[
 C|y|^{2(\alpha-N)}
 \left(\int_{B_{2r}(y)}|z-y|^{-a}|u(z)|^p\dd z\right)^2
 \le C|y|^{2(\alpha-N)} r^{N-\alpha}\to0 .
\]
Indeed, summing \eqref{eq:mass} over concentric dyadic annuli, we obtain
the exponent $N-p\beta-a=(N-\alpha)/2$ for the integral before taking
the square. Consequently the last expression is bounded by
$C(r/|y|^2)^{N-\alpha}$, as required.

\smallskip
\noindent\textit{Step 2. Identities for the singular weight.} Fix $y$
and $r$ and set $\eta_\varepsilon=\eta(1-\chi(\cdot/\varepsilon))$. We
multiply the equation by $v\eta_\varepsilon^2$ and integrate by parts.
To pass to the limit, we observe that $v\eta_\varepsilon\to v\eta$ in
$H^1$ and $v\nabla\eta_\varepsilon\to v\nabla\eta$ in $L^2$. Both
squared errors are bounded by $C\|v\|_{C^1(\overline B_1)}^2\varepsilon^{N-2-2a}$ for $\varepsilon$ sufficiently small. At
this stage the norm may depend on the center and scale. Since
$(I_\alpha*|v|^p)|v|^p|x|^{-2a}\mathbf 1_{B_2}$ is integrable, we obtain
by dominated convergence
\[
 \int (I_\alpha*|v|^p)|v|^p\eta^2
 =\int|\nabla(v\eta)|^2-\int v^2|\nabla\eta|^2
\]
without assuming that $v\eta^2\in H^1$. Similarly, expanding the square
and integrating by parts for the truncated functions, we obtain in the
limit the Hardy identity
\[
 \int |\nabla(v\eta)|^2-h^2\int |x|^{-2}v^2\eta^2
 =\int |x|^{2-N}|\nabla(|x|^\beta v\chi)|^2.
\]
To see this, it suffices to observe that, with or without the inner
cutoff, the integral on the right-hand side over $B_{2\varepsilon}$ is
bounded by
\[
 C\|v\|_{C^1(\overline B_1)}^2\int_0^{2\varepsilon}t^{2\beta-1}\dd t
 \longrightarrow0 .
\]

\smallskip
\noindent\textit{Step 3. Estimate of the interaction term.} Applying
Proposition~\ref{prop:comparison} to the nonnegative function
$\eta|v|^p$ with $s=a$, we have
\begin{align*}
 &\iint I_\alpha(x-z)|v(x)|^p|v(z)|^p\eta(x)\eta(z)\dd x\dd z\\
 &\quad\ge R(a)\iint I_\alpha(x-z)|v(x)|^p|v(z)|^p
             |x|^{-2a}\chi(x)\chi(z)\dd x\dd z\\
 &\quad=R(a)\left(\int (I_\alpha*|v|^p)|v|^p\eta^2-\mathcal E\right),
\end{align*}
where
\[
 \mathcal E=\iint I_\alpha(x-z)|v(x)|^p|v(z)|^p
    |x|^{-2a}\chi(x)(\chi(x)-\chi(z))\dd x\dd z .
\]
All these integrals are absolutely convergent by local boundedness and
\eqref{eq:tail}. Substituting the above inequality into
\eqref{eq:defect} and using the two identities just established, we
deduce from $\kappa h^2=(p-1+pR(a))(h^2-a^2)$ that
\begin{align*}
 &(p-1+pR(a)-\lambda)\int |x|^{2-N}|\nabla(|x|^\beta v\chi)|^2
 +(\kappa-\lambda)h^2\int |x|^{-2}v^2\eta^2\\
 &\quad\le (p-1+pR(a))\int v^2
       (|\nabla\eta|^2-a^2|x|^{-2}\eta^2)
       +pR(a)\mathcal E+\delta(y,r).
\end{align*}
Observe that the integrand in the first term on the right vanishes
outside $1\le|x|\le2$. Since $\lambda\le\kappa$, the coefficient of the
first integral on the left is at least $(p-1+pR(a))a^2/h^2>0$. In
particular, this term still controls the weighted Dirichlet integral
when the second coefficient is zero.

It remains to estimate the error due to the cutoff. Only those pairs
with $|x|<2$ and $|z|>1$ can give a positive contribution to $\mathcal E$. We first consider $1/2\le|x|<2$ and $1<|z|\le4$. Choose a
nonnegative smooth function $\zeta$ supported in $\mathcal A$ and equal
to one on $1/2\le|x|\le4$. By \eqref{eq:exterior}, the contribution of
these pairs is bounded by
\[
 C\iint I_\alpha(x-z)|v(x)|^p|v(z)|^p\zeta(x)\zeta(z)\dd x\dd z
 \le C\int_{\mathcal A}v^2 .
\]
For all the remaining pairs giving a positive contribution we have
$|x-z|\ge|z|/2$. Hence their contribution is bounded by
\[
 C\left(\int_{B_2}|x|^{-2a}|v|^p\right)
   \left(\int_{|z|>1}|z|^{\alpha-N}|v(z)|^p\dd z\right).
\]
By \eqref{eq:uniformtail} the first factor is uniformly bounded. This
proves the desired inequality. If $v$ converges to zero in $L^2$ on
compact annuli, \eqref{eq:shell} gives the same convergence in $L^p$.
Splitting the second factor at a fixed large radius and using
\eqref{eq:uniformtail} outside this radius proves the last assertion.
\end{proof}

\subsection{Compactness on annuli}

We first study the convergence of the rescaled solutions on compact
annuli. Set $w(t,\theta)=e^{\beta t}u(e^t\theta)$. For $y=0$, changing
variables in the first integral of \eqref{eq:cutoff} gives
$\int_{B_r}|x|^{2-N}|\nabla(|x|^\beta u)|^2$. Since the corresponding
coefficient is strictly positive and the right-hand side is bounded
independently of $r$, we may let $r\to\infty$. Passing to polar
coordinates, we obtain
\begin{equation}\label{eq:energy}
 \int_{\R\times\Sn}\!\left(|\partial_t w|^2+|\nabla_\theta w|^2\right)
 \dd t\dd\theta
 =\int_{\RN}|x|^{2-N}|\nabla(|x|^\beta u)|^2<\infty .
\end{equation}
If $\lambda<\kappa$, the second term gives
$\int_{\R\times\Sn}w^2=\int_{\RN}|x|^{-2a-2}u^2<\infty$.

Let $\rho_j\to\infty$ be an arbitrary sequence. On each bounded cylinder
the gradients of $w(\log\rho_j+\cdot,\cdot)$ converge to zero in $L^2$
by \eqref{eq:energy}, while the functions are bounded in $L^2$ by
\eqref{eq:mass}. We may therefore choose a subsequence whose averages
over $[0,1]\times\Sn$ converge to some constant $\ell$. By Poincar\'e's
inequality on any larger bounded cylinder, the functions converge to the
same constant there. Returning to the original variables and setting
$v_j(x)=\rho_j^\beta u(\rho_jx)$, we obtain
\begin{equation}\label{eq:weaklimit}
 v_j\longrightarrow v=\ell|x|^{-\beta}
 \quad\text{strongly in } H^1 \text{ on every compact annulus}.
\end{equation}
In particular, if $\lambda<\kappa$, the square integrability of $w$
implies that $\ell=0$.

Since the exponent is supercritical, strong convergence in $H^1$ on
annuli alone does not suffice to pass to the limit in the nonlocal term.
To exclude concentration, we shall apply Lemma~\ref{lem:cutoff} at a
scale larger than that of a possible concentration point and smaller
than that of the annulus.

\begin{lemma}\label{lem:peaks}
The sequence defined in \eqref{eq:weaklimit} is locally uniformly
bounded in $\RN\setminus\{0\}$.
\end{lemma}
\begin{proof}
We argue by contradiction. Suppose that there exist a bounded open
annulus $D$ whose closure does not contain the origin and a compact
subset of this annulus on which the suprema tend to infinity along a
subsequence. Let the maximum of $\operatorname{dist}(x,\partial D)^\beta|v_j(x)|$ on $\overline D$ be attained at $y_j$, and denote
\[
 d_j=\operatorname{dist}(y_j,\partial D),\qquad
 \varepsilon_j=|v_j(y_j)|^{-1/\beta}.
\]
By maximality, $\varepsilon_j/d_j\to0$ and $\varepsilon_j\to0$. Set
$g_j(x)=\varepsilon_j^\beta v_j(y_j+\varepsilon_j x)$. Then $|g_j(0)|=1$
and $|g_j|\le2^\beta$ in $B_{d_j/(2\varepsilon_j)}$. These functions
satisfy \eqref{eq:e} and the estimates in \eqref{eq:mass} at every
center. Their potentials are uniformly bounded on $B_1$ for large $j$ by
the local bound on $B_2$ and \eqref{eq:uniformtail}. The interior
estimates yield a uniform $C^1$ bound in $B_{1/2}$. Since $|g_j(0)|=1$,
it follows that $|\beta g_j+x\cdot\nabla g_j|\ge\beta/2$ in a fixed ball
$B_\delta$. Thus, using $\partial_r(r^\beta g_j)=r^{\beta-1}(\beta g_j+x\cdot\nabla g_j)$, we obtain
\begin{equation}\label{eq:peak}
 \int_{B_\delta}|x|^{2-N}|\nabla(|x|^\beta g_j)|^2
 \ge \frac{\beta^2}{4}\int_{B_\delta}|x|^{2\beta-2-2h}\dd x
 =:c_0>0 .
\end{equation}

Take a bounded annulus $D'$ containing $\overline D$ and separated from
the origin. We choose the intermediate scale
\[
 r_j=\max\left\{\sqrt{\varepsilon_j},
        \|v_j-v\|_{L^2(D')}^{1/(N-2\beta)}\right\}.
\]
Since $N-2\beta>0$, it follows from \eqref{eq:weaklimit} that $r_j\to0$.
Moreover, by the choice of this scale,
\[
 \frac{\varepsilon_j}{r_j}\le\sqrt{\varepsilon_j},\qquad
 r_j^{2\beta-N}\|v_j-v\|_{L^2(D')}^2\le\|v_j-v\|_{L^2(D')}.
\]
Let $z_j(x)=r_j^\beta v_j(y_j+r_j x)$. For each fixed $L$, we have
$y_j+r_j B_L\subset D'$ for all sufficiently large $j$, even if $y_j$
approaches $\partial D$. Thus
\[
 \int_{B_L}|z_j|^2\le
 2r_j^{2\beta-N}\|v_j-v\|_{L^2(D')}^2+
 2|B_L|r_j^{2\beta}\|v\|_{L^\infty(D')}^2\longrightarrow0 .
\]
In terms of the original solution, $z_j$ is obtained by rescaling about
$\rho_j y_j$ with scale $\rho_j r_j$. Since $|y_j|$ is bounded away from
zero and $r_j\to0$, the second condition in \eqref{eq:regimes} is
satisfied. Applying Lemma~\ref{lem:cutoff} and using the convergence
just proved, we see that the left-hand side of the following inequality
tends to zero. However, by scaling and \eqref{eq:peak}, we have
\[
 \int_{B_1}|x|^{2-N}|\nabla(|x|^\beta z_j)|^2
 =\int_{B_{r_j/\varepsilon_j}}|x|^{2-N}|\nabla(|x|^\beta g_j)|^2
 \ge c_0
\]
for all sufficiently large $j$. This contradiction completes the proof.
\end{proof}

\subsection{Identification of the limit}\label{sec:identification}

We first give a regularity argument which will also be used in
Sections~\ref{sec:exist} and~\ref{sec:local}. Consider a family of weak
solutions uniformly bounded in a bounded open neighborhood of a compact
set, with a common bound in \eqref{eq:tail}. On this compact set the
part of the potential generated outside the neighborhood and its first
derivatives are uniformly bounded by the tail estimate and the positive
distance to the complement.
For two points at distance $\delta$, we estimate the local part of the
potential by splitting the domain of integration. The contribution from
points within distance $2\delta$ of either point is $O(\delta^\alpha)$.
By the mean value theorem, the difference over the remaining region is
bounded by $C\delta\int_{2\delta}^C t^{\alpha-2}\dd t$. Thus
$I_\alpha*|u|^p$ is uniformly H\"older continuous of any fixed order
less than $\min\{1,\alpha\}$. Applying the interior $W^{2,q}$ estimates
with $q>N$ and using the local Lipschitz continuity of $z\mapsto |z|^{p-2}z$, we obtain from the Schauder estimates a uniform interior
$C^{2,\gamma}$ bound for some $\gamma>0$.

For $v_j$ the required bounds away from the origin follow from
Lemma~\ref{lem:peaks}, \eqref{eq:mass} and \eqref{eq:uniformtail}.
Hence, up to a subsequence, the convergence in \eqref{eq:weaklimit} also
holds in $C^2_{\mathrm{loc}}(\RN\setminus\{0\})$.

To pass to the limit in the Riesz potential, we estimate separately the
integrals near the origin and near infinity. For $K>1$, $K^{-1}\le |x|\le K$ and $L>2K$, we deduce from \eqref{eq:uniformtail} that
\[
 \int_{|y|>L}I_\alpha(x-y)|v_j(y)|^p\dd y
 \le C L^{\alpha-p\beta}\longrightarrow0\qquad(L\to\infty).
\]
Thus the integral at infinity cannot give rise to an additional constant
in the limit. Near the origin, for $\varepsilon<1/(2K)$, we have
\[
 \int_{|y|<\varepsilon}I_\alpha(x-y)|v_j(y)|^p\dd y
 \le C_K\varepsilon^{N-p\beta}
\]
by \eqref{eq:mass}. On the remaining annulus we use the local uniform
convergence of the solutions and the local integrability of the kernel.
Combining these estimates, we obtain $I_\alpha*|v_j|^p\to I_\alpha*|v|^p$ locally uniformly away from the origin. Passing to the
limit in the equation and using \eqref{eq:powers}, we arrive at
\[
 \ell\big(\beta(N-2-\beta)-|\ell|^{2p-2}M(a)\big)=0,
 \qquad \ell\in\{0,-A,A\}.
\]

We next prove that $\ell$ is independent of the subsequence. The average
of $w$ over $[T,T+1]\times\Sn$ is a bounded continuous function of $T$.
Its set of limit points as $T\to\infty$ is the intersection of the
closures of the images of $[T_0,\infty)$. These closures are nested
compact intervals, so the intersection is connected. By the above
argument it is contained in $\{0,-A,A\}$ and hence consists of a single
point.

Thus every sequence of radii tending to infinity admits a subsequence
with the same limit. Consequently the whole family converges to
$\ell|x|^{-\beta}$ in $C^2_{\mathrm{loc}}(\RN\setminus\{0\})$, and its
potentials converge locally uniformly there to
$I_\alpha*(|\ell|^p|\cdot|^{-p\beta})$.

\subsection{Exclusion of the zero limit}

We now prove that the limiting profile is nontrivial. Suppose to the
contrary that $\ell=0$. By the uniform convergence on the unit sphere,
we obtain, as $|x|\to\infty$,
\[
 |u(x)|=o(|x|^{-\beta}),\qquad
 (I_\alpha*|u|^p)(x)|u(x)|^{p-2}=o(|x|^{-2}).
\]
In the case $p=2$, the second estimate follows from the convergence of
the potentials. Fix $0<d<\beta<(N-2)/2$. On $|x|\ge R$, for $R$
sufficiently large, the coefficient in the equation is strictly less
than $d(N-2-d)|x|^{-2}$. For any $\varepsilon>0$, consider the function
\[
 Z(x)=C|x|^{-(N-2-d)}+\varepsilon |x|^{-d}
\]
which satisfies $-\Delta Z=d(N-2-d)|x|^{-2}Z$ in this region. We choose
$C$ independent of $\varepsilon$ such that $Z\ge|u|$ on $|x|=R$. Since
$d<\beta$, the same inequality holds on all sufficiently large spheres.
In the annulus between the two spheres, each of the functions $f=\pm u/Z$ satisfies
\[
 \Delta f+2\nabla\log Z\cdot\nabla f
 =\left(\frac{d(N-2-d)}{|x|^2}-(I_\alpha*|u|^p)|u|^{p-2}\right)f .
\]
As the coefficient on the right is strictly positive, neither function
can attain a positive maximum in the interior. By the maximum principle,
letting the outer radius tend to infinity and then letting
$\varepsilon\downarrow0$, we obtain $|u(x)|\le C |x|^{-(N-2-d)}$ for
$|x|\ge R$. Since $N-2-d>(N-2)/2$, it follows that
\eqref{eq:boundedmean} holds. In view of Lemma~\ref{lem:poho}, this
contradicts the supercriticality of the exponent.

We are now in a position to prove the sharp lower bound. If
$\Lambda_\infty(u)<\kappa$, we can take $\lambda$ strictly between these
two numbers. For all sufficiently large $R$, we then have
$\Lambda_R(u)\le\lambda$. By \eqref{eq:energy} and the additional $L^2$
integrability of $w$, we must have $\ell=0$, which we have just ruled
out. Thus \eqref{eq:exteriorlower} follows, since
$\Lambda_\infty(u)\le1$ and $\Lambda_R(u)\le\Lambda(u)$ for any radius.
In particular, $\kappa\le1$. Combining this conclusion with the results
in Section~\ref{sec:necessary}, we obtain the necessity in
Theorem~\ref{th:main}. In Section~\ref{sec:exist} we shall show that the
range so obtained is precisely $\mathcal P_{N,\alpha}$.

Finally, suppose that $\kappa=1$. We may take $\lambda=1$ in the above
argument even when the exterior quotients tend to one from above. If
$\Lambda_R(u)\le
\kappa$ for some $R$, we can take $\lambda=\kappa$. In particular, this
holds when $\Lambda(u)=\kappa$, since in this case
$\Lambda_R(u)\le\kappa$ for every $R$. In either case we have $\ell=\pm A$, which proves \eqref{eq:limit}. By uniform convergence on the unit
sphere, the solution has a fixed sign outside a sufficiently large ball.
Since the exterior of this ball is connected, $u$ has exactly one
unbounded nodal domain.

If, in addition, $u$ is stable in the whole space,
Proposition~\ref{prop:nodes} rules out the existence of bounded nodal
domains. Since $\sigma u>0$ outside a ball, it follows that $\sigma u\ge0$ in $\RN$. Applying the strong minimum principle to the
superharmonic function $\sigma u$, we conclude that $\sigma u>0$ in
$\RN$.

\section{Construction of positive radial stable solutions}\label{sec:exist}

In this section, we construct a positive radial stable solution by
approximating the singular solution in the unit ball and then
rescaling at the origin. Throughout the section, we assume that $0<a<k$.
Let $A$ be given by \eqref{eq:asym} and put
\[
 S(x)=A|x|^{-\beta},\qquad
 \mathcal F(v)=(I_\alpha*v^p)v^{p-1}\quad(v\ge0).
\]
It follows from $p\beta=(N+\alpha)/2-a\in(\alpha,N)$ and \eqref{eq:powers} that
\begin{equation}\label{eq:sing}
 \begin{aligned}
 (I_\alpha*S^p)(x)&=A^p M(a)|x|^{\alpha-p\beta},\\
 \mathcal F(S)&=\beta(N-2-\beta)|x|^{-2}S=-\Delta S.
\end{aligned}
\end{equation}
Since $\beta<N-2$, the flux across $\partial B_\varepsilon$ is
$O(\varepsilon^{N-2-\beta})$. Thus the equation holds in
the sense of distributions across the origin. Moreover,
$S\in H^1_{\mathrm{loc}}(\RN)$ since $\beta<h$.
The following lemma gives the optimal stability constant and
shows that both terms in \eqref{eq:stab} are well defined for $S$ even when the
support of the test function contains the origin.

\begin{lemma}\label{lem:sing}
We have $\Lambda(S)=\kappa$. If $v$ is measurable and $0\le v\le S$ almost everywhere, then
for any $\varphi\in C_c^1(\RN)$ we have
$\mathcal B_v[\varphi]\le\kappa\int|\nabla\varphi|^2$.
\end{lemma}

\begin{proof}
By \eqref{eq:sing}, the first term in $\mathcal B_S[\varphi]$ is
$(p-1)\beta(N-2-\beta)\int |x|^{-2}\varphi^2$. For brevity, write $\beta(p-1)=b$.
Applying \eqref{eq:SW} with $g=|x|^{-1}\varphi$, we bound the second term by
$p A^{2p-2}M(0)\int |x|^{-2}\varphi^2$. Hence Hardy's inequality gives
$\Lambda(S)\le\kappa$.
For the sharp estimate of the interaction term, we refer to \cite[Theorem~B]{MVS}.

To prove the reverse inequality, we take
$\varphi(x)=|x|^{-h}\chi((\log |x|)/L)$, where $\chi$ is the cutoff
function used in the proof of
Proposition~\ref{prop:comparison}. By a direct calculation, the quotient of the
Dirichlet integral by $\int |x|^{-2}\varphi^2$ is equal to
$h^2+L^{-2}\int_\R|\chi'|^2/\int_\R\chi^2$.
On the other hand, since $b+h=(N+\alpha)/2$, we have
\[
 \frac{\displaystyle\iint I_\alpha(x-y)S(x)^{p-1}S(y)^{p-1}
        \varphi(x)\varphi(y)\dd x\dd y}
      {A^{2p-2}\int |x|^{-2}\varphi^2}
 \longrightarrow M(0)
\]
by the last step in the proof of Proposition~\ref{prop:comparison}.
Thus the same sequence of test functions approaches equality in
both estimates. Consequently, $\Lambda(S)=\kappa$.

Finally, if $0\le v\le S$, the absolute value of each integrand in
$\mathcal B_v[\varphi]$ is bounded above by the corresponding integrand in
$\mathcal B_S[|\varphi|]$. By Hardy's inequality and \eqref{eq:SW}, both
integrals converge absolutely
and the desired inequality follows. By density, the same estimates
hold for $H_0^1$ functions on a ball extended by zero outside the ball.
\end{proof}

\subsection{Monotone iteration in the unit ball}

In the rest of this section, we assume that \eqref{eq:criterion} holds.
To construct a regular solution below $S$, we first prescribe a
smaller multiple of $S$ outside the unit ball. For related
constructions in fractional equations and the regularization
of stable cones, see \cite[Section~7]{DDW} and \cite{CLWY,HIK}. More
precisely, for any $0<\lambda<1$, we
prescribe $\lambda S$ on $\RN\setminus B_1$ and consider the following problem
\begin{equation}\label{eq:ball}
 -\Delta U_\lambda=\mathcal F(U_\lambda)\quad\text{in }B_1,\qquad
 U_\lambda=\lambda A\quad\text{on }\partial B_1 .
\end{equation}
At each step, the convolution includes the prescribed exterior values.

Let $v_0=\lambda A$ in $B_1$ and $v_0=\lambda S$ outside the ball. We define
$v_{j+1}$ by solving the
linear Dirichlet problem with right-hand side $\mathcal F(v_j)$ and the same
boundary and exterior values. By the maximum principle and
the inequality
$-\Delta(\lambda S)=\lambda\mathcal F(S)\ge\mathcal F(\lambda S)$,
we obtain by induction that
\[
             v_0\le v_j\le v_{j+1}\le\lambda S .
\]
Indeed, $\mathcal F$ preserves order. For the upper bound, we compare each
iterate with the supersolution by testing with the positive part
of $v_{j+1}-\lambda S$. This test is admissible since the right-hand sides are
bounded by $A\beta(N-2-\beta)|x|^{-\beta-2}$, which belongs to
$L^{2N/(N+2)}(B_1)$ in view of $\beta<h$.
Each Dirichlet problem thus has a unique solution in $H^1(B_1)$ with
the prescribed trace.

Applying monotone convergence to the potentials and dominated
convergence to the right-hand sides in $L^{2N/(N+2)}$, we obtain a solution
$U_\lambda$ to \eqref{eq:ball}. The Dirichlet estimate also gives strong convergence
in $H^1(B_1)$. Uniqueness at each step implies that the iterates and
their limit are radial. Comparing the iterates for different
parameters, we have $U_\lambda\le U_\mu$ whenever $\lambda<\mu<1$.

\begin{lemma}\label{lem:reg}
The solution $U_\lambda$ belongs to $C^2(B_1)\cap C^1(\overline B_1)$, where
the derivatives on the
boundary are taken from the interior. Moreover, it is bounded
and strictly decreasing with respect to the radius in $B_1$.
\end{lemma}
\begin{proof}
We first improve the estimate near the origin. Choose $0<\gamma<\beta$ such that
$\gamma(N-2-\gamma)=\lambda^{2p-2}\beta(N-2-\beta)$. Since $U_\lambda\le\lambda S$, we have
\[
 -\Delta U_\lambda\le\lambda^{2p-2}\beta(N-2-\beta)|x|^{-2}U_\lambda.
\]
On the other hand, $\lambda A|x|^{-\gamma}$ satisfies the corresponding equality
and has the same boundary value. Taking the positive part of the
difference as a test function and applying Hardy's inequality,
we deduce from $\lambda^{2p-2}\beta(N-2-\beta)<(N-2)^2/4$ that
$U_\lambda\le\lambda A|x|^{-\gamma}$.

For $0<r=|x|<1/4$, we divide the domain of integration in the Riesz
potential into three parts separated by $|y|=2r$ and $|y|=1$.
By a change of variables in the inner ball, radial integration
over the annulus and the prescribed decay outside the unit ball,
we obtain
\[
 (I_\alpha*U_\lambda^p)(x)\le C_\lambda(1+|\log r|+r^{\alpha-p\gamma}).
\]
The logarithmic term arises when $p\gamma=\alpha$.
Noting that $(p-2)\gamma\le(p-2)\beta=2+\alpha-p\beta<2$ and
$(2p-2)\gamma-\alpha<2$, we can choose
$\varepsilon=\varepsilon(\lambda)\in(0,1)$ such that
\[
 (I_\alpha*U_\lambda^p) U_\lambda^{p-2}\le C_\lambda r^{-2+\varepsilon}.
\]
We next show that the solution is bounded at the origin.
Away from the origin, the standard interior estimates apply by
local boundedness. Integrating the radial equation, we obtain
\begin{equation}\label{eq:rad}
 -U_\lambda'(r)=r^{1-N}\int_0^r
 t^{N-1}\mathcal F(U_\lambda)(t)\dd t .
\end{equation}
Indeed, $\mathcal F(U_\lambda)\le\mathcal F(S)$, and the latter function is
integrable near zero.
A nonzero constant of integration in $r^{N-1}U_\lambda'(r)$ would contradict
$\int_0^1 |U_\lambda'|^2r^{N-1}\dd r<\infty$.

Suppose that $U_\lambda=O(r^{-\sigma})$ for some $0\le\sigma\le\gamma$.
Substituting the preceding estimates
into the radial identity gives $|U_\lambda'|\le C r^{-1+\varepsilon-\sigma}$.
If $\sigma>\varepsilon/2$, integration improves the exponent to
$\sigma-\varepsilon/2$, even when a
logarithmic term occurs. If $\sigma\le\varepsilon/2$, the derivative is integrable
at zero. Thus, after finitely many iterations, the solution
is bounded.

It follows that $I_\alpha*U_\lambda^p$ is uniformly bounded in $B_1$. Indeed,
on $|y|\le2$ the density is bounded and the kernel is locally integrable.
On $|y|>2$ the desired bound follows from the exterior values and \eqref{eq:tail}.
Thus the right-hand side of \eqref{eq:ball} is bounded. Applying the Dirichlet
estimates to $U_\lambda-\lambda A$, we obtain $U_\lambda\in W^{2,q}(B_1)$
for any $1<q<\infty$.
Choosing $q>N$, we see that the gradient extends continuously to
the boundary from the interior and that the boundary value agrees
pointwise with $\lambda S$. By the argument in
Section~\ref{sec:identification}, we also obtain
$C^2$ regularity at the origin.
The strict monotonicity now follows from \eqref{eq:rad}. By continuity, the
inequality $U_\lambda\le U_\mu$ holds pointwise.
\end{proof}

\subsection{A comparison principle below the singular solution}

We now study the limit of the preceding family as $\lambda\uparrow1$.
For this purpose, we first establish a comparison principle
which also holds in the limiting case $\kappa=1$.
Following the convexity argument of Brezis and V\'azquez \cite{BV},
we impose the order of the traces and that of the exterior values
separately. We shall use this distinction again in Section~\ref{sec:local}.

\begin{lemma}\label{lem:ordered}
Suppose that $\kappa\le1$ and let $B$ be a ball. Let $v,w$ be measurable functions
on $\RN$ satisfying $0\le v,w\le S$ almost everywhere.
Assume that $v,w\in H^1(B)$ are weak solutions of $-\Delta v=\mathcal F(v)$
and $-\Delta w=\mathcal F(w)$, respectively,
in $B$. If $v\le w$ almost everywhere outside $B$ and the trace of $v$ is
less than or equal to that of $w$ on $\partial B$, then $v\le w$ almost everywhere in $B$.
\end{lemma}

\begin{proof}
By the ordering of the traces, we have $z=(v-w)_+\in H_0^1(B)$.
We extend this function by zero outside the ball. Suppose, on the contrary,
that $z\ne0$.
By convexity and the order of the exterior values, $v^p-w^p\le p S^{p-1}z$ almost
everywhere in $\RN$. By strict convexity, the inequality is strict
on $\{z>0\}$, a set of positive measure. Since the kernel is positive
and $z\le S$, we have, away from the origin,
\[
 I_\alpha*(v^p-w^p)<p\,I_\alpha*(S^{p-1}z)\le p(I_\alpha*S^p)<\infty .
\]
On $\{z>0\}$ we have
\[
 \mathcal F(v)-\mathcal F(w)
 =(I_\alpha*w^p)(v^{p-1}-w^{p-1})+v^{p-1}\big(I_\alpha*(v^p-w^p)\big).
\]
In the second term, we first estimate $I_\alpha*(v^p-w^p)$ by the strict inequality
above. Since its upper bound is nonnegative, we can then use $0<v^{p-1}\le S^{p-1}$.
Combining this with $v^{p-1}-w^{p-1}\le(p-1)S^{p-2}z$, we obtain
\begin{equation}\label{eq:linear}
 \mathcal F(v)-\mathcal F(w)
 <(p-1)(I_\alpha*S^p) S^{p-2}z+p S^{p-1}(I_\alpha*(S^{p-1}z)).
\end{equation}
Here the strict inequality comes from the convolution, even
when $p=2$. The right-hand side is bounded by $(2p-1)\mathcal F(S)$ in
$L^{2N/(N+2)}(B)$, since $z\le S$ and $\beta<h$.
Taking $z$ as a test function in the difference of the two
equations and applying Lemma~\ref{lem:sing}, we obtain
\[
 \int|\nabla z|^2
 =\int_B(\mathcal F(v)-\mathcal F(w))z
 <\mathcal B_S[z]\le\kappa\int|\nabla z|^2 .
\]
This contradicts the assumption $\kappa\le1$ and completes the proof.
\end{proof}

Let $W=\lim_{\lambda\uparrow1}U_\lambda$. By dominated convergence with
majorant $\mathcal F(S)$, the right-hand
sides converge in $L^{2N/(N+2)}(B_1)$. The Dirichlet estimate for
$U_\lambda-\lambda A$ gives strong
convergence in $H^1(B_1)$. Consequently, $W$ has trace $A$ and is a weak
solution in $B_1$, with $W=S$ outside the ball.
Applying Lemma~\ref{lem:ordered} with $v=S$ and $w=W$, we obtain the reverse inequality
and hence $W=S$ almost everywhere.

By the monotonicity of $W$ and the continuity of $S$, we can approach
any positive radius from both sides by radii of equality. Thus
$W(r)=S(r)$ for any $r>0$. Since $U_\lambda(0)\ge U_\lambda(r)$ and
$S(r)\to\infty$ as $r\downarrow0$, we deduce that $U_\lambda(0)\to\infty$ as
$\lambda\uparrow1$.

Next, we compare the solution with its dilations.
For any $\mu>1$, let $v(x)=\mu^\beta U_\lambda(\mu x)$. Then
$v=\lambda S\ge U_\lambda$ outside $B_{1/\mu}$.
Both functions solve the equation in the smaller ball, and the
traces are ordered since $v$ agrees with $\lambda S$ on its boundary.
It follows from Lemma~\ref{lem:ordered} that
\begin{equation}\label{eq:order}
 U_\lambda(x)\le\mu^\beta U_\lambda(\mu x)
 \qquad (x\in\RN,\ \mu>1).
\end{equation}
In particular, $r^\beta U_\lambda(r)$ is nondecreasing with respect to the radius.

\subsection{Construction of an entire solution by rescaling}

In order to obtain a solution in the whole space, we normalize
the value at the origin. Let $\rho_\lambda=U_\lambda(0)^{-1/\beta}$ and define
$w_\lambda(x)=\rho_\lambda^\beta U_\lambda(\rho_\lambda x)$ in $\RN$. We claim that
\[
 0<w_\lambda\le \min\{1,S\},\qquad w_\lambda(0)=1,\qquad
 -\Delta w_\lambda=\mathcal F(w_\lambda)\quad\text{in }B_{1/\rho_\lambda}.
\]
Indeed, the equation follows from $2\beta(p-1)=\alpha+2$ upon rescaling both the
solution and the exterior values. Since $\min\{1,S\}^p$ has finite weighted
tail by $p\beta>\alpha$, the local $C^{2,\gamma}$ estimates of
Section~\ref{sec:identification} hold uniformly on
each fixed ball for $\lambda$ sufficiently close to one.
Passing to a subsequence, we obtain convergence in $C^2_{\mathrm{loc}}$ to a
radial function $U$. By dominated convergence, the potentials
converge pointwise to the potential of the limit. Thus the
limit is a classical solution with $U(0)=1$, $0\le U\le S$ and the required
integrability at infinity. The strong minimum principle gives
positivity, and Lemma~\ref{lem:sing} implies $\Lambda(U)\le\kappa\le1$.
Integrating the radial equation yields $U'(r)<0$ for $r>0$.

For any $\mu>1$, we pass to the limit in \eqref{eq:order} to obtain that
$\mu^\beta U(\mu x)-U(x)$ is nonnegative. Since $\mathcal F$ preserves
order, this difference is
superharmonic. Being positive at the origin, it is positive
everywhere by the strong minimum principle. Therefore, $r^\beta U(r)$ is
strictly increasing and has a limit $\ell\in(0,A]$.

It remains to determine $\ell$. As $\rho\to\infty$, the function
$\rho^\beta U(\rho x)$ converges
pointwise away from zero to $\ell|x|^{-\beta}$ and is bounded by $S$.
On each compact annulus the nonlinearities are bounded by $\mathcal F(S)$,
and $(I_\alpha*S^p)(x)<\infty$ for $x\ne0$. Applying dominated convergence first to the
potentials and then to the weak formulation, we see that the
limit solves the equation away from zero.
By \eqref{eq:powers}, we have $\ell^{2p-2}M(a)=\beta(N-2-\beta)$ and hence $\ell=A$.

For any test function supported in a fixed annulus, the same
argument gives convergence of the quadratic forms to $\mathcal B_S$.
In the original variables the support lies outside any
prescribed ball for $\rho$ sufficiently large. Using the annular
tests in Lemma~\ref{lem:sing}, we deduce that $\Lambda_R(U)\ge\kappa$ for any $R$.
Combining the two inequalities, we have $\Lambda_\infty(U)=\Lambda(U)=\kappa$.
This completes the proofs of Theorems~\ref{th:main} and~\ref{th:rigid}.

Finally, the positive radial solution obtained above has Morse
index zero and is stable outside any ball. Together with the
solution constructed in the critical case in Section~\ref{sec:necessary}, this
proves the sufficiency in Theorem~\ref{th:index}.

\section{The endpoints of the stability interval}\label{sec:shape}

In this section, we prove Theorem~\ref{th:interval}. We first express the
stability condition in terms of a function of one variable
and then study the number and location of its zeros.
For $N>2$, let $b=(\alpha+2)/2$ and put
\begin{equation}\label{eq:Phi}
 \Phi(s)=h^2-b(h+s)-(h+s)(h+b-s)R(s),\qquad
 0\le s\le\min\{h,k\}.
\end{equation}
For $0<a<k$, it follows from $(p-1)\beta=b$ and $h^2-a^2=\beta(h+a)$ that
\[
 \Phi(a)=h^2(1-\kappa).
\]
Hence \eqref{eq:criterion} holds if and only if $\Phi(a)\ge0$. In view of
$R(a)>0$, a necessary
condition is $h^2>b(h+a)$, which implies $h>b$. Thus, every stable solution
is trivial whenever $N\le\alpha+4$.

In what follows, we assume that $h>b$. As $p$ varies from two to
infinity, $a=h-b/(p-1)$ increases from $h-b$ to $h$. Noting that $k=h+2-b$,
we see why it is
necessary to distinguish two cases at $\alpha=2$. For $0<\alpha\le2$, the
inequality $a<k$ always holds, while for $\alpha>2$
it is equivalent to $p<p_*$.

Consequently, in order to determine all the admissible exponents,
it suffices to find those $s\in[h-b,\min\{h,k\})$ such that $\Phi(s)\ge0$.
If this set is nonempty,
let $s_-$ denote its least element. Then
\begin{equation}\label{eq:JL}
 p_{\JL}=1+\frac{b}{h-s_-}.
\end{equation}
In particular, $p_{\JL}=2$ whenever $\Phi(h-b)\ge0$. Otherwise, if $s_-$ exists, it is the
first zero of $\Phi$ in the above interval. We shall prove that $\Phi$ has
at most two zeros there. If the stability interval is closed and
has positive length, its upper endpoint is determined by the last
zero $s_+$ through the relation $p_+=1+b/(h-s_+)$. At each endpoint corresponding to
a zero of $\Phi$, we have $\kappa=1$. Hence the rigidity assertion in
Theorem~\ref{th:rigid}
holds at such an endpoint.
For $N\ge33$, we shall also obtain the characterization \eqref{eq:alpha1} of
$\alpha_1(N)$ by
studying the minimum of a strictly monotone family of functions.

\subsection{The number of zeros}

Let $c=h^2/b-h$. Since $\Phi(s)=b(c-s)-(h+s)(h+b-s)R(s)$, it follows that
any admissible $s$ satisfies $s<c$.
For $0\le s<\min\{c,k,h\}$, we introduce the function
\begin{equation}\label{eq:log}
 L(s)=\log\frac{(h+s)(h+b-s)R(s)}{b(c-s)} .
\end{equation}
The desired inequality is now equivalent to $L(s)\le0$.
We first consider $L$ on the whole interval of definition, so
that we can make use of the signs of $L$ and $L'$ at the origin.
We shall then restrict our attention to $s\ge h-b$.

\begin{lemma}\label{lem:zeros}
If $c\ge k$, then $L$ is strictly concave and has at most one zero.
If $c<k$, then the function has at most two zeros and the set on
which it is nonpositive is an interval, possibly empty or
reduced to one point.
\end{lemma}

\begin{proof}
In order to study the derivative, we first use the recurrence
formula for the gamma function. Since $k+\alpha=h+b$, we can combine the
factor $h+b-s$ in \eqref{eq:log} with the corresponding gamma factor. Thus, for
some constant $C>0$ independent of $s$, we have
\[
 (h+b-s)R(s)=\frac{C}{h+b+s}
 \frac{\Gamma((h+b+2+s)/2)\Gamma((h+b+2-s)/2)}
      {\Gamma((k+s)/2)\Gamma((k-s)/2)} .
\]
Recall that, for $\psi=(\log\Gamma)'$ and any $x,y>0$,
\[
 \psi(y)-\psi(x)=\int_0^\infty
          \frac{e^{-xt}-e^{-yt}}{1-e^{-t}}\dd t .
\]
Differentiating the logarithm, making the change of variables
$t\mapsto 2t$ in the above integrals and using $h+b+2-k=2b$, we obtain
\begin{align}
 L'(s)&=\frac1{h+s}-\frac1{h+b+s}+\frac1{c-s}
 -\int_0^\infty(e^{st}-e^{-st})e^{-kt}P(t)\dd t,
 \label{eq:logprime}\\
 P(t)&=\frac{1-e^{-2bt}}{1-e^{-2t}},\qquad t>0 .\notag
\end{align}
Observe that $P$ is strictly decreasing from $b$
to one. Indeed, this follows by logarithmic differentiation
from the fact that $z/(e^{zt}-1)$ is decreasing in $z>0$.
Writing the three rational terms as exponential integrals,
we have $L'(s)=\int_\R e^{st}G(t)\dd t$, where
\[
 G(t)=
 \begin{cases}
 e^{ht}-e^{(h+b)t}+e^{kt}P(-t),&t<0,\\
 e^{-ct}-e^{-kt}P(t),&t>0 .
 \end{cases}
\]
On each compact subinterval, the exponential decay of the
integrands justifies differentiation under the integral sign.
Clearly, $G(t)>0$ for $t<0$. If $c\ge k$, we also have $G(t)<0$ for $t>0$. Differentiating
once more, we obtain $L''<0$. The strict concavity, together with
$L(0)=\log((h+b)/(h-b))>0$, implies that the function has at most one zero.

Suppose next that $c<k$. By the strict monotonicity just proved,
there exists a unique $\tau>0$ such that $e^{(k-c)\tau}=P(\tau)$. Thus,
$G<0$ in $(0,\tau)$ and $G>0$ in $(\tau,\infty)$.
It follows that
\[
 L'''(s)-\tau L''(s)=\int_\R t(t-\tau)e^{st}G(t)\dd t>0 .
\]
Consequently, $e^{-\tau s}L''(s)$ is strictly increasing. This implies that
$L'$ first decreases and then increases, where either of these
two intervals may be empty. Since $L'(0)=1/h-1/(h+b)+1/c>0$, the set on which $L'<0$ is
an interval. In view of $L(0)>0$, the function $L$ has at most one zero
on the decreasing interval and at most one after it. Hence its
nonpositive set is an interval. In particular, if the minimum
is zero, the minimizer is the only point of this set.
\end{proof}

\subsection{The case of Riesz orders at most two}

By Euler's product formula for the gamma function, we have
\begin{equation}\label{eq:product}
 R(s)=\prod_{j=0}^{\infty}
 \frac{1-s^2/(k+2j)^2}{1-s^2/(k+\alpha+2j)^2}.
\end{equation}
Assume that $0<\alpha\le2$. Then $k\ge h$. If we replace $\alpha$ by $2$ in
the denominators
while keeping $k$ fixed, each factor can only decrease. Since
the resulting product telescopes to $1-s^2/k^2$, we obtain $R(s)\ge1-s^2/k^2$.

We first consider the case $c\le k$. For any $0\le s<h$, we have
\[
 (h+s)(h+b-s)R(s)\ge 2bh\,\frac{k-s}{k}
 > b(c-s).
\]
In fact, the quadratic factor is concave and is bounded below by
$2bh$ on $[0,h]$. Moreover, $k=h+2-b<2h$ since $h>b>1$. This proves that no exponent is
admissible in this case. Passing to the limit at $s=h$, we also obtain $\Phi(h)\le0$.

We next assume that $c>k$. If $k>h$, then $L$ admits a continuous extension
to $h$. By strict concavity and $L(0)>0$, the inequality $L\le0$ has a solution
in $[0,h)$ if and only if $L(h)<0$. Here a zero at $h$ alone does not correspond
to any finite exponent. If $k=h$, then $R(h)=0$. It follows that $\Phi(h)=b(c-h)>0$ and
$L(s)\to-\infty$ as $s\uparrow h$.

Combining these observations with Lemma~\ref{lem:zeros}, we conclude that
the stability set, if nonempty, is a closed half-line.
Moreover, it is nonempty if and only if $\Phi(h)>0$, or equivalently,
\begin{equation}\label{eq:hcrit}
                  h>2b(1+R(h)).
\end{equation}

In order to verify \eqref{eq:hcrit}, we first compare the values in successive
dimensions. In the case $1<b<2$, we fix $b$ and claim that $R(h)$
is strictly decreasing with respect to $h$. Indeed, the two
denominators before squaring in each factor of \eqref{eq:product} are
$h+2-b+2j$ and $h+b+2j$.
By the identity
\[
 \frac{\mathrm d}{\mathrm d h}\log\left(1-\frac{h^2}{(h+z)^2}\right)
 =-\frac{2h}{(h+z)(2h+z)}\quad(z>0),
\]
and the inequality $2-b<b$, each factor is strictly decreasing.
Since the product is positive, it suffices to retain the strict
inequality in the first factor when passing to the limit. We now take $h=4$
and put $y=b/2\in(1/2,1)$.
Using the recurrence formula for the gamma function in \eqref{eq:M}, we have
\[
 R(4)=\frac{1-y}{y}
 +\frac{(1-y)^2(2y-1)}{(4-y)(3-y)(1+y)}
 \qquad (h=4).
\]
Hence $4<2b(1+R(4))<9/2$, since the second fraction is positive and less than $1/24$.
Recalling that $h$ takes half-integer values, we conclude that
\eqref{eq:hcrit} holds if and only if $N\ge11$.

It remains to consider $b=2$. In this case, $k=h$ and $R(s)=1-s^2/h^2$, and the
same conclusion follows directly. Moreover, \eqref{eq:criterion} is equivalent to
$(1+R(a))(pR(a)-1)\le0$, that is, $(\beta+2)(2h-\beta)\le h^2$. Solving this
inequality for $0<\beta<h$, we obtain
$\beta\le h-1-\sqrt{2h+1}$. Substituting $\beta=2/(p-1)$ and taking into
account the restriction $p\ge2$,
we obtain \eqref{eq:Newton} for $N\ge11$.

\subsection{The case of Riesz orders larger than two}
In this case, $k<h$ and $c-k=((h-b)^2-2b)/b$. It follows that, for $h>b$ and $N\ge11$,
the three cases $c>k$, $c=k$ and $c<k$ correspond to $\alpha<\alpha_0$,
$\alpha=\alpha_0$ and $\alpha>\alpha_0$, respectively.

Suppose first that $c>k$. Then $L(s)\to-\infty$ as $s\uparrow k$.
By strict concavity and $L(0)>0$, the function has a unique zero
before $k$. Restricting ourselves to $s\ge h-b$, we obtain the stability
interval $[p_{\JL},p_*)$.

When $c=k$, the function $R$ has a simple zero at $k$.
We claim that the stability interval is nonempty if and only if
\begin{equation}\label{eq:equal}
            (h+k)(h+b-k)(-R'(k))< b ,
\end{equation}
where the derivative is taken from the left. In fact, the
above inequality is equivalent to $L(k-)<0$. If $L(k-)\ge0$, then the concavity
and $L(0)>0$ imply strict positivity in the interior. If \eqref{eq:equal} holds,
the same argument as in the first case yields $[p_{\JL},p_*)$.

Finally, suppose that $c<k$. Since $L(s)\to+\infty$ as the argument tends to $c$
from the left, it follows from Lemma~\ref{lem:zeros} that after imposing
$s\ge h-b$ we obtain either a compact interval or the empty set.
Thus it suffices to determine whether the minimum of $L$ on
$[h-b,c)$ is nonpositive. This minimum is attained, since the function
diverges at the right endpoint and $c-(h-b)=(h-b)^2/b>0$.

We first exclude nontrivial stable solutions for $N\le10$.
In view of the restriction obtained at the beginning of the
section, it suffices to consider $2<b<h\le4$. Let $d=h-b$.
Then $0<d<2$, $k=d+2<4$, $\alpha<6$ and $c=d+d^2/b<k$.
As in the preceding subsection, we compare the product with
the telescoping product obtained by replacing the shift by six.
For $d\le s<c$, this gives
\[
 R(s)\ge \prod_{j=0}^2\left(1-\frac{s^2}{(k+2j)^2}\right)
 \ge\frac5{12}\left(1-\frac{s^2}{k^2}\right).
\]
Indeed, the second and third factors are bounded below by $5/9$
and $3/4$, respectively. We thus obtain
\[
 \frac{(h+s)(h+b-s)R(s)}{b(k-s)}
 \ge \frac{5h}{6k}\left(1+\frac{s}{k}\right)
 > \frac56\left(1+\frac d4\right)
 >\frac d2
 >\frac{d^2}{2b}
 \ge \frac{c-s}{k-s}.
\]
Here the last inequality follows from the fact that the last
quotient is decreasing in $s$. Hence the stability inequality
cannot hold, which proves the desired nonexistence result.

\subsection{Monotonicity with respect to the Riesz order}

In order to determine when the stability interval contains its
upper endpoint, we compare the minima corresponding to different
Riesz orders. Fix $N\ge11$, so that $h\ge9/2$, and let
\[
 b_0=h+1-\sqrt{2h+1},\qquad d=h-b.
\]
Then $2b_0-2=\alpha_0$ and $b_0>7/3$. By the preceding discussion, we need only
consider $b_0\le b<h$, for which $d>0$ and $d^2\le 2b$. We observe that the interval
$d\le s<k$ has length two for every $b$.
Thus, by setting $s=d+t$, we can work on the fixed interval $0\le t<2$.
With this change of variables we have $p=1+b/(b-t)$.
Let $R_b$ denote the function defined by \eqref{eq:M} with $\alpha=2b-2$. We introduce
\begin{equation}\label{eq:Q}
 Q_b(t)=\frac{bt+(h+d+t)(2b-t)R_b(d+t)}{d^2},
 \qquad 0\le t\le2.
\end{equation}
Since $\Phi(d+t)=d^2(1-Q_b(t))$, the condition for admissibility is precisely $Q_b(t)\le1$
for $t<2$. We include the endpoint $t=2$ in the definition in order
to take the minimum on a closed interval.

\begin{lemma}\label{lem:order}
For any fixed $0\le t\le2$, the function $Q_b(t)$ is strictly increasing with
respect to $b$ in $[b_0,h)$. Moreover, its minimum over $0\le t\le2$ is continuous
and strictly increasing, and tends to infinity as $b\uparrow h$.
\end{lemma}

\begin{proof}
We first prove the strict monotonicity for each fixed argument.
At $t=2$ the assertion follows immediately from $Q_b(2)=2b/d^2$.
For $0\le t<2$, by \eqref{eq:M} we have
\begin{equation}\label{eq:ratio}
 R_b(d+t)=
 \frac{\Gamma(1+d/2)^2\Gamma(h+t/2)\Gamma(b-t/2)}
 {\Gamma(1+d+t/2)\Gamma(1-t/2)\Gamma((h+b)/2)^2}.
\end{equation}
Let $\psi=(\log\Gamma)'$. Recalling that $d=h-b$ and differentiating the logarithm
with respect to $b$ for fixed $h,t$, we obtain
\[
 \frac{\mathrm d}{\mathrm d b}\log R_b(d+t)
 =\int_0^{(d+t)/2}\!
 \left[\psi'(1+d/2+v)-\psi'(b-t/2+v)\right]\dd v .
\]
If $b-t/2\ge1+d/2$, the right-hand side is nonnegative by the monotonicity
of $\psi'$. In the other case, $\psi(1+d+t/2)-\psi((h+b)/2)>0$. Integrating
and omitting this
positive contribution from the upper limit, we deduce that
\[
 \frac{\mathrm d}{\mathrm d b}\log R_b(d+t)
 >-\int_{b-t/2}^{1+d/2}\!\psi'(x)\dd x
 >-\log\frac{1+d}{2b-t-1}>-\log2 .
\]
To see this, we use $\psi'(x)<1/(x-1/2)$ for $x>1/2$, which follows by summing
$(x+j)^{-2}<1/(x+j-1/2)-1/(x+j+1/2)$, together with the inequality
$(1+\sqrt{2b})/(2b-3)<2$ for $b\ge7/3$.
In the latter case we also have $d^2\le2b<d+4$, and hence $d<8/3$.
On the other hand, the logarithmic derivative of the factor
multiplying the gamma quotient in the second term of \eqref{eq:Q} is
\[
 \frac2d+\frac2{2b-t}-\frac1{h+d+t}>\frac2d .
\]
Combining the above estimates and noting that $3/4>\log2$, we conclude
that the second term is strictly increasing in either case.
Since the first term is nondecreasing, the first assertion follows.

We next consider the minimum. Since $1/\Gamma$ vanishes at the origin,
the right-hand side of \eqref{eq:ratio} extends continuously in both variables
to $t=2$, with value zero there. Hence the minimum over $[0,2]$ depends
continuously on $b$. To see that it is strictly increasing,
let $b'<b''$ and take any minimizer $t''$ corresponding to $b''$. Then
\[
 \min_{[0,2]}Q_{b'}\le Q_{b'}(t'')<Q_{b''}(t'')=\min_{[0,2]}Q_{b''}.
\]
Suppose that the minima remain bounded as $b\uparrow h$.
By the first term in \eqref{eq:Q}, the corresponding minimizing points $t$
must tend to zero. It follows that $R_b(d+t)\to1$. Thus the second term
tends to infinity, a contradiction.
\end{proof}

We now complete the classification of the admissible exponents.
For $b=b_0$, we have $d=\sqrt{N-1}-1$, $b=d^2/2$ and $c=k=d+2$.
Using $1/\Gamma(z)\sim z$ near zero in \eqref{eq:ratio}, we obtain
\[
 -R'(k)=
 \frac{\Gamma(1+d/2)^2\Gamma(h+1)\Gamma(b-1)}
      {2\Gamma(d+2)\Gamma((h+b)/2)^2}.
\]
Noting that $h+b-k=2(b-1)$ and $(h+k)h/b=(d+2)^3/(2d)$, we deduce from the
recurrence formula for
the gamma function that
\begin{equation}\label{eq:common}
 \frac{(h+k)(h+b-k)(-R'(k))}{b}
 =\frac{(d+2)^3}{2d}
 \frac{\Gamma(1+d/2)^2\,\Gamma(h)\Gamma(b)}
      {\Gamma(d+2)\,\Gamma((h+b)/2)^2}
 =:\mathcal C(d).
\end{equation}
By Lemma~\ref{lem:dimension} in Appendix~\ref{app:dimension}, the inequality
$\mathcal C(\sqrt{N-1}-1)<1$ holds
if and only if $N\ge33$ among the integers $N\ge11$.

If $11\le N\le32$, then \eqref{eq:equal} fails at $b_0$. Hence
$Q_{b_0}(t)>1$ for any $t<2$, whereas $Q_{b_0}(2)=1$.
By Lemma~\ref{lem:order}, there are no admissible exponents for $b>b_0$.

If $N\ge33$, it follows from \eqref{eq:equal} that $Q_{b_0}(t)<1$ for $t$
sufficiently close to $2$
from the left. Consequently, by the continuity, strict monotonicity
and limiting behavior of the minimum, there exists a unique $\alpha_1\in(\alpha_0,N-4)$
such that
\begin{equation}\label{eq:alpha1}
 \min_{0\le t\le2} Q_{(\alpha_1+2)/2}(t)=1 .
\end{equation}
For $b>b_0$, we have $Q_b(2)>1$. Hence whenever the minimum is at most one,
it is attained at $t<2$. If the minimum is strictly less than one,
continuity and Lemma~\ref{lem:zeros} imply that the admissible exponents
form a closed interval of positive length. If the minimum is
equal to one, every admissible point is a zero of $\Phi$.
Since these points form a nonempty interval and there are at
most two zeros, this interval must reduce to one point.
This completes the proof of Theorem~\ref{th:interval}.

\subsection{The unique exponent at the largest admissible Riesz order}

We finally consider the case in which the two endpoints
coincide. In view of the restriction $p\ge2$, it is natural to ask
whether the only admissible exponent can be equal to two.
In the following proposition, $\log_2$ denotes the logarithm to base two.

\begin{proposition}\label{prop:transition}
Let $\alpha=\alpha_1(N)$. Then the unique admissible exponent is greater than two
if $33\le N\le50$ and is equal to two for all sufficiently large $N$.
Moreover, as $N\to\infty$, we have, with $h=(N-2)/2$,
\begin{equation}\label{eq:largeN}
 N-4-\alpha_1(N)=
 4\log_2 h-3\log_2(\log_2 h)+\log_2(\pi/4)+o(1).
\end{equation}
\end{proposition}

\begin{proof}
Let $b_1=(\alpha_1+2)/2$ and $d_1=h-b_1$. It follows from \eqref{eq:alpha1}
that the minimum of $Q_{b_1}$ is one.
Since $t=0$ corresponds to $p=2$, it suffices to determine whether
the minimum is attained at the left endpoint.
For $b\in[b_0,h)$ and $d=h-b$, by \eqref{eq:ratio} we have
\begin{equation}\label{eq:atTwo}
 Q_b(0)=\frac{2b(h+d)}{d^2}
 \frac{\Gamma(1+d/2)^2}{\Gamma(1+d)}
 \frac{\Gamma(h)\Gamma(b)}{\Gamma((h+b)/2)^2}.
\end{equation}
We first show that the minimum cannot be attained at the left
endpoint in the stated range of dimensions. The first quotient
of gamma functions is strictly decreasing in $d$, since its
logarithmic derivative $\psi(1+d/2)-\psi(1+d)$ is negative. By the logarithmic
convexity of the gamma function, the second quotient is at least
one. For $b=b_0$, we have $2b=d^2$ and $d=\sqrt{N-1}-1$. If $33\le N\le50$,
then $d\le6$ and $h+d\ge29/2+\sqrt{32}>20$.
Consequently,
\[
 Q_{b_1}(0)>Q_{b_0}(0)
 \ge (h+d)\frac{\Gamma(4)^2}{\Gamma(7)}
 =\frac{h+d}{20}>1
\]
by Lemma~\ref{lem:order}. Therefore, $p=2$ is not admissible in this case.

We next consider the case where $h$ is sufficiently large.
To estimate $d_1$, we apply Taylor's formula at the midpoint and
use \eqref{eq:trig} below to obtain
\[
 0\le\log\frac{\Gamma(h)\Gamma(b)}{\Gamma((h+b)/2)^2}
 \le \frac{d^2}{4(b-1/2)} .
\]
On the other hand, by Stirling's formula, as $d\to\infty$, we have
\[
 \frac{\Gamma(1+d/2)^2}{\Gamma(1+d)}
 =\sqrt{\frac{\pi d}{2}}\,2^{-d}\big(1+O(d^{-1})\big).
\]
We now choose $d=3\log_2 h$. Then $b=h-d>b_0$ for all sufficiently large $h$,
and substituting the two estimates into \eqref{eq:atTwo}, we obtain
$Q_b(0)=O(h^2d^{-3/2}2^{-d})=o(1)$.
It follows from Lemma~\ref{lem:order} that $b<b_1$ and hence $d_1<3\log_2 h$.

Let $t_1$ be a point at which $Q_{b_1}$ attains its minimum.
Estimating the first term by one, we obtain $0\le t_1\le d_1^2/b_1=o(1)$.
Denote the second term in \eqref{eq:Q} with $b=b_1$ by $W(t)$.
For any $0\le t\le1$, a direct calculation gives
\begin{align*}
 \frac{W'(t)}{W(t)}
 &=\frac{1}{h+d_1+t}-\frac{1}{2b_1-t}\\
 &\quad+\frac12\big[\psi(h+t/2)-\psi(b_1-t/2)
            -\psi(1+d_1+t/2)+\psi(1-t/2)\big].
\end{align*}
In each difference of digamma functions the two arguments
are bounded below by $1/2$ and differ by $d_1+t$.
By the monotonicity of $\psi'$ and the mean value theorem, we have
$|W'(t)/W(t)|\le C(1+d_1)$ uniformly for $0\le t\le1$. For $h$ sufficiently
large, $t_1<1$ and $W(t_1)\le1$.
It follows that
\[
 Q_{b_1}'(t_1)\ge \frac{b_1}{d_1^2}-C(1+d_1)>0 ,
\]
where we have used $d_1=O(\log h)$ and $b_1/h\to1$ in the last inequality.
Thus the minimum cannot be attained at an interior point,
which implies $t_1=0$.

Finally, we derive the asymptotic expansion.
Since $Q_{b_1}(0)=1$, we deduce that $d_1\to\infty$ from \eqref{eq:atTwo}.
Indeed, $b_1/h\to1$ and the
last quotient of gamma functions is bounded below by one.
Applying the Taylor and Stirling estimates above to \eqref{eq:atTwo}, we obtain
\[
 1=\sqrt{2\pi}\,h^2 d_1^{-3/2}2^{-d_1}(1+o(1)).
\]
Taking logarithms to base two on both sides, we have
\[
 d_1=2\log_2 h-\frac32\log_2 d_1+\frac12\log_2(2\pi)+o(1).
\]
Since $d_1=O(\log h)$ and $d_1\to\infty$, it follows first that
$d_1\sim2\log_2 h$ and then that
$\log_2 d_1=1+\log_2(\log_2 h)+o(1)$. Substituting this relation into the
preceding equality
and using $N-4-\alpha_1=2d_1$, we obtain \eqref{eq:largeN}.
\end{proof}

\section{Nodal domains and nonradial solutions}\label{sec:profiles}

We first estimate the number of bounded nodal domains in terms of the
Morse index. For the critical Choquard equation on the sphere, Chen and
Zhang \cite[Lemmas~7.4 and~7.5]{CZ} proved that the second variation is
negative definite on the span of the nodal restrictions for $p\ge2$. In
$\RN$ the energy may be infinite. We shall use only the restrictions to
bounded nodal domains, without imposing any regularity on the nodal set.

\begin{proposition}\label{prop:nodes}
If the Morse index of a classical solution is $m<\infty$, then it has at
most $m$ bounded nodal domains. In particular, a stable solution has no
bounded nodal domain. Moreover, a nontrivial radial stable solution has
a constant sign and its absolute value decreases strictly with the
radius.
\end{proposition}
\begin{proof}
Let $\Omega$ be a bounded component of $\{u\ne0\}$. We first show that
the restriction of $w=u\mathbf 1_\Omega$ to $\Omega$ belongs to
$H_0^1(\Omega)$. In fact, the truncations
$\operatorname{sgn}(u)(|u|-\varepsilon)_+\mathbf 1_\Omega$ have compact
support in $\Omega$ since $u=0$ on $\partial\Omega$. Applying the
dominated convergence theorem to the functions and their gradients gives
convergence to the nodal restriction in $H^1$. On a ball containing
$\overline\Omega$, the coefficients are bounded and the local
integrability of the kernel gives a bounded integral operator on $L^2$.
Thus we may take $w$ as a test function in the equation and define
$Q_u[w]$ by continuity.

Let $\Omega_1,\ldots,\Omega_j$ be distinct bounded nodal domains. Set
$\varphi=\sum_{i=1}^j c_i u\mathbf 1_{\Omega_i}$ and
$f=\sum_{i=1}^j c_i |u|^p\mathbf 1_{\Omega_i}$. By the above
approximation,
$\nabla(u\mathbf 1_{\Omega_i})=\mathbf 1_{\Omega_i}\nabla u$ almost
everywhere. Testing the equation with each nodal restriction and using
the disjointness of the domains, we obtain
\[
 Q_u[\varphi]=
 -(p-2)\sum_{i=1}^j c_i^2
    \int_{\Omega_i}(I_\alpha*|u|^p)|u|^p
 -p\iint I_\alpha(x-y) f(x)f(y)\dd x\dd y .
\]
If the coefficients are not all zero, then $f\ne0$ in $L^2$. Hence the
double integral is strictly positive by Remark~\ref{rem:positive}. It
follows that the quadratic form is negative definite on the span of the
nodal restrictions, even for $p=2$ when the first term vanishes.

We now approximate the $j$ restrictions by smooth functions compactly
supported in a common ball, with convergence in $H_0^1$. The matrices of
the quadratic form converge entrywise and are therefore negative
definite for sufficiently large indices. Thus $j\le m$ by the definition
of the Morse index. This proves the last assertion of
Theorem~\ref{th:index}.

For a radial solution, the equation away from the origin is a linear
ordinary differential equation with continuous potential
$(I_\alpha*|u|^p)|u|^{p-2}$. If $u(0)=0$, integrating twice gives
$\sup_{B_r}|u|\le Cr^2\sup_{B_r}|u|$ for $r$ small. Hence $u$ vanishes
near the origin and, by uniqueness, in the whole space. Thus the first
positive zero of a nontrivial radial solution would enclose a bounded
nodal domain, which is impossible for a stable solution.

For a nontrivial radial stable solution, choose $\sigma$ such that
$\sigma u(0)>0$. Then $\sigma u>0$ everywhere and integration of the
equation gives
\[
 -r^{N-1}(\sigma u)'(r)=
 \int_0^r t^{N-1}(I_\alpha*|u|^p)(t)|u(t)|^{p-1}\dd t>0\qquad(r>0).
\]
\end{proof}

Next, we construct nonradial stable solutions for which the lower bound
of Theorem~\ref{th:rigid} is strict. We shall see that extending a
radial solution to be independent of the additional variables preserves
its optimal stability constant and decreases the lower bound in
\eqref{eq:kappa}.

\begin{proposition}[Solutions independent of some variables]\label{prop:lift}
Let $n$ be an integer satisfying $\alpha<n<N$ and suppose that
$p\in\mathcal P_{n,\alpha}$. Then the constants in \eqref{eq:kappa}
satisfy $\kappa_N<\kappa_n\le1$. In particular,
$p\in\mathcal P_{N,\alpha}$. Moreover, there exists a positive stable
classical solution $U$ in $\RN$ which is not radial about any point and
satisfies $\Lambda_\infty^{(N)}(U)=\Lambda^{(N)}(U)=\kappa_n$. Here the
superscripts denote the ambient dimensions.
\end{proposition}
\begin{proof}
Write $x=(x',z)\in\R^n\times\R^{N-n}$. Let $u$ be the positive radial
solution given by Theorem~\ref{th:main} in dimension $n$ and set
$U(x)=u(x')$. We recall that $\Lambda^{(n)}(u)=\kappa_n$. For $x'\ne0$,
integrating with respect to the last variables gives
\[
 \begin{aligned}
 \int_{\R^{N-n}} I_\alpha^{(N)}(x',z)\dd z
 &=c_{N,\alpha}|x'|^{\alpha-n}
   \int_{\R^{N-n}}(1+|z|^2)^{-(N-\alpha)/2}\dd z\\
 &=c_{N,\alpha}|x'|^{\alpha-n}
   \frac{\pi^{(N-n)/2}\Gamma((n-\alpha)/2)}{\Gamma((N-\alpha)/2)}
   =I_\alpha^{(n)}(x').
 \end{aligned}
\]
Since $n>\alpha$, the integral is finite. Thus, by Tonelli's theorem,
\[
 (I_\alpha^{(N)}*U^p)(x',z)=(I_\alpha^{(n)}*u^p)(x'),
\]
where the convolutions are taken in the indicated dimensions. Hence $U$
solves \eqref{eq:e} and satisfies \eqref{eq:tail}.

To prove stability, for any $\varphi\in C_c^1(\RN)$ set
$\psi(x')=\|\varphi(x',\cdot)\|_{L^2(\R^{N-n})}$. By the triangle
inequality applied to difference quotients,
$\int_{\R^n}|\nabla\psi|^2\le\int_{\RN}|\nabla_{x'}\varphi|^2$. By the
identity for the potentials, the local term agrees with that for $\psi$
in dimension $n$. For $x'\ne y'$ and any displacement $v$ in the
remaining variables, the Cauchy--Schwarz inequality gives
\[
 \int_{\R^{N-n}}\varphi(x',z)\varphi(y',z-v)\dd z
 \le \psi(x')\psi(y').
\]
By the positivity of $u$, we may multiply by the kernel and
$u(x')^{p-1}u(y')^{p-1}$ and integrate. Applying the identity for the
kernel, we bound the interaction by the corresponding integral in
dimension $n$. By density, the estimate in dimension $n$ applies to the
compactly supported $H^1$ function $\psi$. Hence
$\Lambda^{(N)}(U)\le\kappa_n\le1$.

Conversely, for any $f\in C_c^1(\R^n)$, choose $\chi\in C_c^1(\R^{N-n})$
such that $\|\chi\|_2=1$. Taking
$f(x')L^{-(N-n)/2}\chi(z/L)$
as a test function, we find that its Dirichlet integral is given by
\[
 \int_{\R^n}|\nabla f|^2+
 L^{-2}\int_{\R^n}f^2\int_{\R^{N-n}}|\nabla\chi|^2 .
\]
The normalization of the cutoff leaves the first term of \eqref{eq:stab}
unchanged. In the interaction, the factor due to translation by $v$ is
$\int_{\R^{N-n}}\chi(z)\chi(z-v/L)\dd z$. Its absolute value is at most
one and it tends to one by continuity of translations in mean square. By
the kernel identity and the compact support of $f$, we may apply the
dominated convergence theorem. Taking the supremum over all nonzero $f$,
we have $\Lambda^{(N)}(U)\ge\Lambda^{(n)}(u)$.

A translation in the $z$ variables preserves the quotient and allows us
to move the support of the test function outside any given ball. Thus
$\Lambda_R^{(N)}(U)=\Lambda^{(N)}(U)=\kappa_n$ for all $R$.

By strict radial monotonicity, $U$ attains its maximum precisely on the
subspace $\{x'=0\}$. This subspace contains more than one point but no
sphere of positive radius in $\RN$. Hence $U$ is not radial about any
point. Moreover, at each nonzero point of this subspace,
$\rho^\beta U(\rho x)=\rho^\beta u(0)\to\infty$. Equality in the lower
bound of Theorem~\ref{th:rigid} would imply a finite limit there.
Therefore, $\kappa_N<\Lambda^{(N)}(U)=\kappa_n$.
\end{proof}

\section{Interior estimates for stable solutions}\label{sec:local}

In proving the interior estimate \eqref{eq:local} by rescaling, we have
to consider two possibilities. We may obtain a nontrivial stable
solution to the Hartree equation in the whole space, or the contribution
of distant points to the potential may give rise to a local term of
power $p-1$. We first establish a Liouville-type theorem for the latter
case. By combining the doubling argument of Pol\'a\v{c}ik, Quittner and
Souplet \cite{PQS} with the estimate for the distant part of the
potential in \cite[Proposition~2.1]{GNTW}, we shall show that these are
the only obstructions to the estimate.

\subsection{A positive lower bound for the coefficient}

\begin{lemma}\label{lem:localvanish}
Let $2\le p<p_0$ and assume that $W$ is continuous in $\RN$ with
$W\ge c>0$. Suppose that $v\in C^2(\RN)$ satisfies the equation and the
stability inequality
\[
 -\Delta v=W|v|^{p-2}v,\qquad
 (p-1)\int W|v|^{p-2}\varphi^2\le\int|\nabla\varphi|^2
 \quad(\varphi\in C_c^1(\RN)).
\]
Then $p>2$ implies $v=0$, whereas for $p=2$ the stability inequality
cannot hold.
\end{lemma}
\begin{proof}
Choose $\chi\in C_c^\infty(B_2)$ such that $0\le\chi\le1$ and $\chi=1$
in $B_1$. If $p=2$, taking $\chi(\cdot/r)$ as a test function gives
$cr^N\le Cr^{N-2}$ for all $r$, a contradiction.

For $p>2$, set $\gamma=2/(p-2)$. Taking $v\eta$ in the stability
inequality and multiplying the equation by $v\eta^2$, we obtain by
integration by parts
\begin{equation}\label{eq:localtest}
 (p-2)\int W|v|^p\eta^2\le\int v^2|\nabla\eta|^2,\qquad
 (p-2)\int|\nabla(v\eta)|^2\le(p-1)\int v^2|\nabla\eta|^2 .
\end{equation}
Choose $\eta=\chi(x/r)^m$ with $m\ge p/(p-2)$. Since $2m-2\ge4m/p$, the
lower bound on the coefficient and H\"older's inequality imply that
\[
 \int |v|^p\eta^2\le
 Cr^{N(1-2/p)-2}\left(\int |v|^p\eta^2\right)^{2/p},
 \qquad \int_{B_r}v^2\le C r^{N-2\gamma}.
\]
If $N-2-2\gamma<0$, letting $r\to\infty$ in the first inequality of
\eqref{eq:localtest} and using the above growth estimate, we obtain
$v=0$. If $N-2-2\gamma=0$, then $N(1-2/p)=2$ and the first estimate
above yields $v\in L^p(\RN)$. Hence by H\"older's inequality,
\[
 r^{-2}\int_{r<|x|<2r}v^2
 \le C\left(\int_{|x|>r}|v|^p\right)^{2/p}\longrightarrow0 .
\]
Using this estimate in \eqref{eq:localtest}, we again deduce that $v=0$.

It remains to consider the case $0<\gamma<h=(N-2)/2$. We first claim
that
\begin{equation}\label{eq:localcomp}
 (p-1)\gamma(N-2-\gamma)>h^2 .
\end{equation}
In fact, since $(p-1)\gamma=\gamma+2$, the reverse inequality would
imply that $0<\gamma\le h-1-\sqrt{2h+1}$. It follows that $N\ge11$ and
$p\ge p_0$, which contradicts our assumption.

We now take $\eta=|x|^{-(h-\gamma)}\chi(x/r)$ in \eqref{eq:localtest}.
As in Lemma~\ref{lem:cutoff}, we first cut off a neighborhood of the
origin. The error on the inner annulus is $O(\varepsilon^{2\gamma})$ and
tends to zero. Applying Hardy's inequality to $v\eta$ in the second
estimate of \eqref{eq:localtest} and noticing that
\[
 (p-2)h^2-(p-1)(h-\gamma)^2
  =(p-1)\gamma(N-2-\gamma)-h^2,
\]
we deduce that
\[
 \big((p-1)\gamma(N-2-\gamma)-h^2\big)
 \int |x|^{-2}v^2\eta^2
 \le C r^{2\gamma-N}\int_{r<|x|<2r} v^2 .
\]
The right-hand side is uniformly bounded by the growth estimate above.
By \eqref{eq:localcomp} and Fatou's lemma,
$\int |x|^{2\gamma-N}v^2<\infty$. On the annulus of integration the
weight is comparable to the corresponding power of the radius. Hence the
right-hand side tends to zero by the finiteness of this integral.
Applying Fatou's lemma once more, we have $v=0$.
\end{proof}

\subsection{Comparison with the local exponent}

\begin{lemma}\label{lem:comparisonlocal}
If $N\ge11$, $p\beta>\alpha$ and
\[
 p\ge p_0:=2+\frac{2}{h-1-\sqrt{2h+1}},
\]
then $p\in\mathcal P_{N,\alpha}$.
\end{lemma}
\begin{proof}
Let $\gamma_0=h-1-\sqrt{2h+1}>0$. By the integrability condition at
infinity and the lower bound on the exponent, we have
\[
 b=\frac{\alpha+2}{2}<2+\frac{2}{p-2}\le\gamma_0+2,
 \qquad \alpha<\alpha_0=N-2-2\sqrt{N-1}.
\]
Since $p\beta-\alpha=2-b+b/(p-1)$ decreases strictly in $p$, the
integrability condition also holds at $p_0$. For $\alpha>2$ we have
$p<p_*$. By $\alpha<\alpha_0$ and Theorem~\ref{th:interval}, the
stability interval is half-open with the integrability threshold as its
right endpoint. For $0<\alpha\le2$ it is a half-line. Hence in both
cases it suffices to show that $p_0$ belongs to this interval.

Hereafter we evaluate $\beta$ and $a$ at $p_0$. Then
$\beta=\gamma_0 b/(\gamma_0+2)<\gamma_0<h$ and
$k-a=2(1-b/(\gamma_0+2))>0$. In view of the identities
$h^2=(\gamma_0+2)(2h-\gamma_0)$ and
$(k-a+\alpha)/(k-a)=(\gamma_0+1)\beta/(\gamma_0-\beta)$, direct
calculation shows that $\kappa<1$ is equivalent to
\begin{equation}\label{eq:ratioJL}
 \frac{k-a+\alpha}{k-a}R(a)
 <\frac{(\gamma_0+2)(2h-\gamma_0-\beta)}{2(2h-\beta)} .
\end{equation}
We first estimate the right-hand side from below. It decreases with
respect to $\beta$ and its value at $\beta=\gamma_0$ is
\[
 \frac{(\gamma_0+2)(h-\gamma_0)}{2h-\gamma_0}
 =\frac{(\sqrt{2h+1}-1)^2}{1+\sqrt{2h+1}}>\frac{19}{17},
\]
since $z\mapsto(z-1)^2/(1+z)$ is increasing for $z>1$ and
$\sqrt{2h+1}\ge\sqrt{10}$. Hence the logarithm of the right-hand side
exceeds $1/9$ by the inequality $\log z>2(z-1)/(z+1)$ for $z>1$.

Next, we estimate the logarithm of the left-hand side from above. Let
$\psi=(\log\Gamma)'$. Applying the recurrence formula for the gamma
function in \eqref{eq:M}, we obtain
\[
 \log\left(\frac{k-a+\alpha}{k-a}R(a)\right)
 =\int_{k/2}^{(k+\alpha)/2}
  \big[\psi(t+1-a/2)+\psi(t+a/2)-2\psi(t)\big]\dd t .
\]
We observe that $t\psi'(t)$ is decreasing. In fact, by the integral
representation of the trigamma function,
\[
 t\psi'(t)=\int_0^\infty e^{-v}\frac{v/t}{1-e^{-v/t}}\dd v .
\]
It follows that $z\mapsto\psi(e^z)$ is concave. Set $D=a(a-2)/4\ge h/2$,
where the inequality follows from $a\ge1+\sqrt{2h+1}$. Applying the
tangent line inequality at $\log t$ to the two shifted terms, we bound
the integrand from above by
\[
 t\psi'(t)\log\left(1+\frac{t-D}{t^2}\right)
 \le t\psi'(t)\frac{t-D}{t^2}
 \le D\psi'(D)\frac{t-D}{t^2}.
\]
In the last inequality we used monotonicity and the change of sign of
the numerator at $D$. Since the endpoints of the interval are
$(h+1\pm\alpha/2)/2$, setting $x=\alpha/(2h+2)$ and integrating gives
the upper bound
\[
 D\psi'(D)\left[\log\frac{1+x}{1-x}
              -\frac{4D}{h+1}\frac{x}{1-x^2}\right].
\]
By $4D/(h+1)\ge 2h/(h+1)\ge18/11$, the bracket is bounded above by
$\log((1+x)/(1-x))-(18/11)x/(1-x^2)$. Differentiating, we find that the
maximum is attained at $y=1/\sqrt{10}$ and equals
$\log((1+y)/(1-y))-2y/(1+y^2)$. Expanding the logarithm in odd powers,
we obtain
\[
 \log\frac{1+y}{1-y}-\frac{2y}{1+y^2}
 =\frac{2y^3}{1+y^2}+2\sum_{j=1}^\infty\frac{y^{2j+1}}{2j+1}
 \le\frac{2y^3}{1+y^2}+\frac{2y^3}{3(1-y^2)} .
\]
By the trigamma estimate in Lemma~\ref{lem:order},
$D\psi'(D)<D/(D-1/2)\le9/7$. Combining these inequalities, we bound the
logarithm of the left-hand side of \eqref{eq:ratioJL} by
\[
 \frac97\,\frac{2}{10\sqrt{10}}\left(\frac{10}{11}+\frac{10}{27}\right)
 <\frac19 .
\]
This proves \eqref{eq:ratioJL}.
\end{proof}

\subsection{Counterexamples on the unit ball}

For any $R>0$ we shall construct a stable solution in $B_R$ such that
$(I_\alpha*|u|^p)(0)u(0)^{p-2}$ is bounded from below by a positive
constant independent of $R$. Rescaling to $B_1$ multiplies this quantity
by $R^2$. In each case we prescribe the exterior values so that the
solution is continuous in the whole space and has compact support.

\begin{lemma}\label{lem:obstruction}
Let $N\ge11$ and $p\ge p_0$. Then for any $R>0$ there exists a
nonnegative radial function $u\in C_c(\RN)\cap C^2(B_R)$ which is
positive on $\overline B_R$, is a stable solution to \eqref{eq:e} in $B_R$ and
satisfies $(I_\alpha*|u|^p)(0)u(0)^{p-2}\ge1/2$.
\end{lemma}
\begin{proof}
We divide the proof into four steps.

\smallskip
\noindent\textit{Step 1.} We first construct a positive radial stable
solution to $-\Delta W=W^{p-1}$ with $W(0)=1$ (see \cite{Farina,JL}). We
include the proof to cover the case $p=p_0$.

Set $\gamma=2/(p-2)$. Then $0<\gamma<h$ and
$(p-1)\gamma(2h-\gamma)\le h^2$. The radial solution with initial values
$W(0)=1$ and $W'(0)=0$ satisfies
\[
 W(r)=1-\int_0^r s^{1-N}\int_0^s t^{N-1}W(t)^{p-1}\dd t\dd s ,
\]
where the right-hand side is a contraction near the constant function
one for small radii. To continue the solution, set
$z(t)=e^{\gamma t}W(e^t)/[\gamma(2h-\gamma)]^{1/(p-2)}$. As long as
$0<z<1$, we have
\[
 z''+2(h-\gamma)z'=\gamma(2h-\gamma)(z-z^{p-1})>0.
\]
Since $z'>0$ near $-\infty$ and $e^{2(h-\gamma)t}z'$ is increasing, $z'$
remains positive. On the other hand, by convexity we have
$z-z^{p-1}\le(p-2)(1-z)$. Hence
\[
 \left(e^{(h-\gamma)t}(1-z)\right)''
 \ge \left(h^2-(p-1)\gamma(2h-\gamma)\right)e^{(h-\gamma)t}(1-z)\ge0 .
\]
The function being differentiated and its first derivative are positive
for sufficiently negative $t$. Thus the function remains positive and
increasing, so $z$ cannot attain one. By continuation of bounded
solutions of this ordinary differential equation, $W$ is positive and
entire. Since $(p-1)W^{p-2}\le h^2 |x|^{-2}$, the stability of this
radial solution follows from Hardy's inequality.

\smallskip
\noindent\textit{Step 2.} Fix $R>0$. We choose exterior values whose
potential in $B_R$ is nearly constant and slightly less than one. The
difference from one will allow us to control the interaction in the
stability inequality.

Take a nontrivial smooth radial function $\zeta\ge0$ supported in
$1<|x|<2$ and set $\zeta_L(y)=\zeta(y/L)$. Given $0<\delta<1/4$, we can
choose $L>2R$ sufficiently large so that
\[
 H(x)=(1-\delta)
 \frac{(I_\alpha*\zeta_L^p)(x)}
      {\sup_{z\in B_R}(I_\alpha*\zeta_L^p)(z)}
 \quad\text{satisfies}\quad 1-2\delta\le H(x)\le1-\delta
 \quad(x\in B_R).
\]
In fact, $|x-y|/|y|\to1$ uniformly for $x\in B_R$ and $y\in\supp\zeta_L$
as $L\to\infty$. Let $\eta$ be a smooth radial cutoff equal to one near
$\overline B_R$ and supported in $B_{2R}$, with $0\le\eta\le1$. Given
$w$ in $B_R$, set $\widetilde w=w$ inside the ball and
$\widetilde w=\eta W$ outside. For $T>0$ write
$\varepsilon=T^{-1-p/(p-2)}$. We choose $T$ so large that throughout
$B_R$,
\begin{equation}\label{eq:shellchoice}
 \frac{2p-1}{p-1}\,\varepsilon\int_{B_{2R}}I_\alpha(x-y)W(y)^p\dd y
 \le\delta.
\end{equation}
We consider the following Dirichlet problem
\[
 -\Delta w=\big(H+\varepsilon I_\alpha*\widetilde w^p\big)w^{p-1}
 \quad\text{in }B_R,\qquad w=W\quad\text{on }\partial B_R.
\]
The right-hand side is increasing on $[0,W]$, and $W$ is a supersolution
by \eqref{eq:shellchoice}. Starting from zero in the ball, we solve
successive linear problems with the prescribed trace. By comparison, the
radial iterates increase and are bounded above by $W$. Their right-hand
sides are bounded by $W^{p-1}$. Hence the estimates in $W^{2,q}(B_R)$
with $q>N$ and dominated convergence yield a solution $0<w\le W$ in
$C^1(\overline B_R)$. By the potential estimates of
Section~\ref{sec:identification}, the solution is classical in the
interior.

\smallskip
\noindent\textit{Step 3.} To obtain a stable solution to the Hartree
equation, we define on $\RN$
\[
 u=T^{-1/(p-2)}\widetilde w+
 \left(\frac{T(1-\delta)}
 {\sup_{z\in B_R}(I_\alpha*\zeta_L^p)(z)}\right)^{1/p}\zeta_L .
\]
The two terms have disjoint supports and the interior and exterior
traces of $\widetilde w$ agree. Hence $u$ is continuous and compactly
supported. In $B_R$, direct calculation gives
\[
\begin{aligned}
 T^{-1}(I_\alpha*u^p)&=H+\varepsilon I_\alpha*\widetilde w^p,\\
 (I_\alpha*u^p)u^{p-2}&=(H+\varepsilon I_\alpha*\widetilde w^p)w^{p-2}.
\end{aligned}
\]
It follows from the equation obtained in Step~2 that the function
defined above solves the Hartree equation in the ball. To verify stability, let
$\varphi\in C_c^1(B_R)$. Both variables in the double integral of
\eqref{eq:stab} are then restricted to the ball, and the coefficient
after rescaling is $pT^{-(2p-2)/(p-2)}=p\varepsilon$. For any
$x,y\in B_R$,
\[
 \begin{aligned}
 2w(x)^{p-1}w(y)^{p-1}|\varphi(x)\varphi(y)|
 &\le w(x)^{p-2}\varphi(x)^2w(y)^p\\
 &\quad+w(y)^{p-2}\varphi(y)^2w(x)^p .
 \end{aligned}
\]
Multiplying by the Riesz kernel and integrating, we bound the
interaction by
$p\varepsilon\int_{B_R}(I_\alpha*\widetilde w^p)w^{p-2}\varphi^2$ in
view of symmetry. Hence
\[
 \begin{aligned}
 \mathcal B_u[\varphi]
 &\le\int_{B_R}\big[(p-1)H
   +(2p-1)\varepsilon(I_\alpha*\widetilde w^p)\big]
            w^{p-2}\varphi^2\\
 &\le(p-1)\int_{B_R} W^{p-2}\varphi^2
 \le\int_{B_R}|\nabla\varphi|^2
 \end{aligned}
\]
where we used \eqref{eq:shellchoice} and the stability of $W$ for the
local equation.

\smallskip
\noindent\textit{Step 4.} We now estimate the potential at the origin.
With $R$ fixed, let $\delta_j\downarrow0$. Choose $L_j>2R$ to satisfy
the bounds on $H$ and then take $T_j\to\infty$ so that
\eqref{eq:shellchoice} holds for each $j$. The two terms in the
coefficient of $w^{p-1}$ converge uniformly in $B_R$ to one and zero,
respectively. By Step~2, the solutions are relatively compact in
$C^1(\overline B_R)$.

Each limit $w_*$ solves $-\Delta w_*=w_*^{p-1}$ with boundary value $W$
and satisfies $0\le w_*\le W$. If $w_*\ne W$, subtracting the equations
and testing with the difference of the solutions, we obtain by strict
convexity
\[
 \int_{B_R}|\nabla(W-w_*)|^2
 =\int_{B_R}(W^{p-1}-w_*^{p-1})(W-w_*)
 <(p-1)\int_{B_R} W^{p-2}(W-w_*)^2,
\]
which contradicts the stability of $W$ by density, since the difference
has zero trace. Hence $w(0)\to1$ and
\[
 (I_\alpha*|u|^p)(0)|u(0)|^{p-2}
  =\big(H(0)+\varepsilon(I_\alpha*\widetilde w^p)(0)\big)
    w(0)^{p-2}\longrightarrow1 .
\]
For each fixed $R$ we need only choose a sufficiently large index, which
may depend on $R$. This proves the lemma.
\end{proof}

\begin{lemma}\label{lem:truncation}
Let $p\in\mathcal P_{N,\alpha}$. Then the assertion of
Lemma~\ref{lem:obstruction} remains true if we replace $1/2$ by
$(I_\alpha*U^p)(0)/2$, where $U$ denotes the positive radial solution
given by Theorem~\ref{th:main}.
\end{lemma}
\begin{proof}
Fix $R>0$. For $L>2R$, we take $\chi(x/L)U(x)$ outside $B_R$, where
$\chi$ is a smooth radial cutoff equal to one in $B_1$ and zero outside
$B_2$, with $0\le\chi\le1$. In $B_R$, we prescribe the boundary value
$U(R)$ and solve \eqref{eq:e} by monotone iteration from zero, keeping
the exterior values fixed.

Indeed, $U$ is a supersolution and the first iterate is at least $U(R)$.
The right-hand sides in the iteration are bounded by $\mathcal F(U)$ in
$B_R$. As in the preceding proof we obtain a radial classical solution
$u_L$ with $U(R)\le u_L\le U$ in the ball, extending continuously to the
exterior values. Since $0\le u_L\le U\le S$ off the origin,
Lemma~\ref{lem:sing} gives stability in $B_R$.

By the same Dirichlet estimates, the solutions are relatively compact in
$C^1(\overline B_R)$ as $L\to\infty$. We extend any subsequential limit
by $U$ outside $B_R$. For each $x$, the potentials converge by dominated
convergence with majorant $I_\alpha(x-\cdot)U^p$. Thus the limit is a
weak solution in $B_R$ with the same trace and exterior values as $U$.
Both functions are bounded above by $S$. Applying
Lemma~\ref{lem:ordered} twice, with the functions interchanged, we
deduce that the limit coincides with $U$. Since $U(0)=1$, the desired
lower bound follows from
\[
 (I_\alpha*u_L^p)(0)u_L(0)^{p-2}\longrightarrow (I_\alpha*U^p)(0)>0.
\]
\end{proof}

\subsection{Normalization and passage to the limit}

\begin{proof}[Proof of Theorem~\ref{th:local}]
We first prove part~\textup{(ii)}. If $p\in\mathcal P_{N,\alpha}$ or
$p\ge p_0$, we use the solution of Lemma~\ref{lem:truncation} or
Lemma~\ref{lem:obstruction}, respectively, in $B_R$. By scaling,
$R^\beta u(R\,\cdot)$ is stable in $B_1$ and is continuous with compact
support in $\RN$. At the origin, the last term on the left-hand side of
\eqref{eq:local} is at least $cR^2$, where $c>0$ is independent of $R$.
Letting $R\to\infty$ gives the desired sequence.

For part~\textup{(i)}, we note that by Lemma~\ref{lem:comparisonlocal}
the conditions $p\beta>\alpha$ and $p\notin\mathcal P_{N,\alpha}$ imply
$p<p_0$.

Hence it suffices to consider the case $p\notin\mathcal P_{N,\alpha}$
and $p<p_0$. We claim that $d(x)M_u(x)$ is uniformly bounded, where
\[
 M_u(x)=|u(x)|^{1/\beta}+
   \big((I_\alpha*|u|^p)(x)|u(x)|^{p-2}\big)^{1/2}.
\]
This function is continuous in $\Omega$ by the potential estimates of
Section~\ref{sec:identification}. Arguing by contradiction, we may
assume that there is a sequence of stable solutions, possibly in
different domains, with $d(x_j)M_{u_j}(x_j)\to\infty$ at interior
points.

On the closed ball of center $x_j$ and radius $d(x_j)/2$, we maximize
the product of $M_{u_j}$ and the distance to the boundary of the ball.
At a maximum point $y_j$, set $r_j=1/M_{u_j}(y_j)$ and
\[
 v_j(x)=r_j^\beta u_j(y_j+r_j x).
\]
Let $D_j=d(x_j)/2-|y_j-x_j|$ be the distance from $y_j$ to the boundary
of this ball. By maximality,
\[
 \frac{D_j}{r_j}=D_j M_{u_j}(y_j)\ge
 \tfrac12 d(x_j) M_{u_j}(x_j)\longrightarrow\infty .
\]
For points in $B_{D_j/2}(y_j)$, the distance to the boundary of the
auxiliary ball is at least $D_j/2$ and hence $M_{u_j}\le 2M_{u_j}(y_j)$.
Since $M_{v_j}(x)=r_j M_{u_j}(y_j+r_jx)$, we obtain
\[
 M_{v_j}(0)=1,\qquad M_{v_j}\le2,\qquad |v_j|\le2^\beta
 \quad\text{in }B_{D_j/(2r_j)} .
\]
By scaling, the equation and the stability inequality hold in these
expanding balls.

To pass to the limit we need to estimate the potential due to distant
points. For $|x|\le K$ and $L>2K$, the mean value theorem gives
\begin{equation}\label{eq:remote}
 \left|\int_{|z|>L}(I_\alpha(x-z)-I_\alpha(z))|v_j(z)|^p\dd z\right|
 \le\frac{CK}{L}(I_\alpha*|v_j|^p)(0).
\end{equation}
This is the scalar form of the estimate in \cite[formula (2.4)]{GNTW}.
Passing to a subsequence if necessary, we distinguish the following two
cases.

\smallskip
\noindent\textit{Bounded potentials at the center.}
Suppose that $(I_\alpha*|v_j|^p)(0)\to T<\infty$. The local bound on
$v_j$ and the bound on $(I_\alpha*|v_j|^p)(0)$ yield uniform bounds for
the integrals in \eqref{eq:tail}. By Section~\ref{sec:identification}, a
subsequence converges in $C^2_{\mathrm{loc}}(\RN)$ to some $v$. By
Fatou's lemma, $(I_\alpha*|v|^p)(0)\le T$, which implies \eqref{eq:tail}
for $v$.

We subtract from each potential its value at the origin. In $B_L$ we can
pass to the limit in the difference by uniform convergence of the
densities and local integrability of the kernels. Outside $B_L$, the
estimate \eqref{eq:remote} bounds the difference by $CK/L$ times a fixed
constant. Letting first the sequence index and then $L$ tend to
infinity, we obtain
\[
 I_\alpha*|v_j|^p\longrightarrow I_\alpha*|v|^p+T-(I_\alpha*|v|^p)(0)
 \quad\text{locally uniformly}.
\]
In view of the equation and the normalization at the origin, we have
\[
 \begin{aligned}
 -\Delta v&=\big(I_\alpha*|v|^p+T-(I_\alpha*|v|^p)(0)\big)|v|^{p-2}v,\\
 |v(0)|^{1/\beta}+\sqrt{T|v(0)|^{p-2}}&=1.
\end{aligned}
\]
For any fixed test function with compact support, the double integral in
the stability inequality converges by local uniform convergence and
local integrability of the kernel. Moreover, it is nonnegative by
Remark~\ref{rem:positive}.

If $T>(I_\alpha*|v|^p)(0)$, omitting this integral yields the stability
inequality in Lemma~\ref{lem:localvanish} with
\[
 W=I_\alpha*|v|^p+T-(I_\alpha*|v|^p)(0).
\]
Since the coefficient has a positive lower bound, this is impossible for
$p=2$. For $p>2$, the lemma gives $v=0$, contradicting the
normalization.

If $T=(I_\alpha*|v|^p)(0)$, we pass to the limit in the full stability
inequality. We obtain a stable classical solution in $\RN$ satisfying
$M_v(0)=1$, contrary to $p\notin\mathcal P_{N,\alpha}$.

\smallskip
\noindent\textit{Diverging potentials at the center.}
Suppose now that $(I_\alpha*|v_j|^p)(0)\to\infty$. We must have $p>2$,
since for $p=2$ the normalization implies that $(I_\alpha*|v_j|^p)(0)$
is at most one. Dividing by $(I_\alpha*|v_j|^p)(0)$, we see that the
contributions from $B_L$ tend to zero locally uniformly for each fixed
$L$. Using \eqref{eq:remote} and then letting $L$ tend to infinity, we
deduce that
\[
 \frac{I_\alpha*|v_j|^p}{(I_\alpha*|v_j|^p)(0)}\longrightarrow1
 \quad\text{locally uniformly}.
\]
To obtain a nontrivial limit, we set
$w_j=(I_\alpha*|v_j|^p)(0)^{1/(p-2)}v_j$. By direct calculation,
\[
\begin{aligned}
 -\Delta w_j&=\frac{I_\alpha*|v_j|^p}{(I_\alpha*|v_j|^p)(0)}|w_j|^{p-2}w_j,\\
 \frac{I_\alpha*|v_j|^p}{(I_\alpha*|v_j|^p)(0)}|w_j|^{p-2}
 &=(I_\alpha*|v_j|^p)|v_j|^{p-2}\le4
\end{aligned}
\]
in the expanding balls. On any fixed ball the ratio of the potentials is
eventually at least $1/2$, so $|w_j|^{p-2}\le8$ there. Since
$(I_\alpha*|v_j|^p)(0)\to\infty$ and $M_{v_j}(0)=1$, we have
$v_j(0)\to0$. Consequently,
\[
 |w_j(0)|^{(p-2)/2}=1-|v_j(0)|^{1/\beta}\longrightarrow1 .
\]
By the interior $W^{2,q}$ estimates with $q>N$, a subsequence converges
in $C^1_{\mathrm{loc}}$ to a weak solution of $-\Delta w=|w|^{p-2}w$,
which is classical by elliptic regularity. Omitting the nonnegative
double integral in the stability inequality for $v_j$, we may pass to
the limit by the above identity for the coefficient. Applying
Lemma~\ref{lem:localvanish} with $W=1$, we obtain a contradiction to
$|w(0)|=1$.

Thus $d(x)M_u(x)\le C$. To estimate the gradient, observe that for
$z\in B_{d(x)/2}(x)$ we have $d(z)\ge d(x)/2$. Hence
$|u(z)|\le C d(x)^{-\beta}$ and $|\Delta u(z)|\le C d(x)^{-\beta-2}$.
Applying the interior gradient estimate
\[
 |\nabla u(x)|\le C\left(d(x)^{-1}
 \sup_{B_{d(x)/2}(x)}|u|+d(x)\sup_{B_{d(x)/2}(x)}|\Delta u|\right)
\]
we obtain \eqref{eq:local}. This completes the proof of the theorem.
\end{proof}

\appendix
\renewcommand{\thesection}{\Alph{section}}
\section{The dimension at the common endpoint}\label{app:dimension}

For $\alpha=\alpha_0$ we have $c=k$. Hence the numerator and denominator
inside the logarithm in \eqref{eq:log} both tend to zero as
$s\uparrow k$. By \eqref{eq:common}, the limit of $L$ from the left is
$\log\mathcal C(\sqrt{N-1}-1)$. To determine the sign of this limit, we
establish the following lemma.

\begin{lemma}\label{lem:dimension}
In the definition \eqref{eq:common}, let $b=d^2/2$ and $h=b+d$, where
$d\ge2$ is real. Then $\mathcal C(d)$ is strictly decreasing. Moreover,
\[
 \mathcal C(\sqrt{31}-1)>1>\mathcal C(\sqrt{32}-1).
\]
\end{lemma}

\begin{proof}
We first prove the monotonicity. Let $m=(h+b)/2$,
$H(d)=\log\Gamma(h)+\log\Gamma(b)-2\log\Gamma(m)$ and
$\psi=(\log\Gamma)'$. Logarithmic differentiation gives
\begin{equation}\label{eq:derC}
 (\log\mathcal C)'=\frac3{d+2}-\frac1d
   -\big(\psi(d+2)-\psi((d+2)/2)\big)+H'(d).
\end{equation}
We shall use the following estimates for the trigamma function, valid
for $x>1/2$,
\begin{equation}\label{eq:trig}
 \frac1x+\frac1{2x^2}<\psi'(x)<\frac1{x-1/2}.
\end{equation}
For the lower bound, we apply the trapezoidal rule to the strictly
convex function $(x+t)^{-2}$ on successive unit intervals and sum the
inequalities. The upper bound follows by telescoping as in
Lemma~\ref{lem:order}. Since $\psi'$ decreases and $m$ is the midpoint,
we have
\[
 H'=(d+1)(\psi(h)-\psi(m))-d(\psi(m)-\psi(b))
 \le\psi(h)-\psi(m)<\frac{d}{d^2+d-1}.
\]
Integrating the lower bound for $\psi'$ from $(d+2)/2$ to $d+2$, we find
that the difference of the digamma functions exceeds $\log 2$. Moreover,
$3/(d+2)-1/d\le2/7$ since $d^2-5d+7>0$, and $d/(d^2+d-1)\le2/5$ for
$d\ge2$. Combining these estimates yields
$(\log\mathcal C)'<2/7-\log2+2/5<0$.

To distinguish the two consecutive dimensions, we need more precise
estimates on $4\le d\le14/3$. Setting $\delta(x)=\psi(x)-\log x$ and
integrating \eqref{eq:trig}, we obtain
\[
 \frac{y-x}{2xy}<\delta(y)-\delta(x)
 <\frac{y-x}{(2x-1)y}\qquad(y>x>1/2).
\]
For the upper bound we used $1/(t-1/2)-1/t\le x/((2x-1)t^2)$ for
$t\ge x$. Separating the logarithmic terms in the formula for the
derivative of the auxiliary function introduced above, we obtain
\[
 H'=\int_0^1\frac{t}{(d+t)(d+1+t)}\dd t
 +(d+1)(\delta(h)-\delta(m))-d(\delta(m)-\delta(b)).
\]
Estimating the denominator at the endpoints and using the last bounds
for the differences, we obtain
\begin{align*}
 H'&>\frac{1}{2(d+1)(d+2)}+\frac1{d(d+2)}
       -\frac{d}{(d^2-1)(d+1)}>0,\\
 H'&<\frac{1}{2d(d+1)}+\frac{d+1}{(d+2)(d^2+d-1)}
       -\frac1{d(d+1)}<\frac1{2d(d+1)} .
\end{align*}
The final inequalities follow from $d^3-2d^2-3d-2>0$ and $d^2>2$,
respectively. On $[4,14/3]$ the function $3/(d+2)-1/d$ decreases from
$1/4$ to $33/140$. By integration of \eqref{eq:trig},
\[
 \log 2+\frac{1}{2(d+2)}
 <\psi(d+2)-\psi((d+2)/2)
 <\log\frac{2d+3}{d+1}.
\]
Hence the lower bound is at least $\log 2+3/40$ and the upper bound at
most $\log(11/5)$. Substituting these estimates into \eqref{eq:derC}, we
obtain
\[
 -\frac59<\frac{33}{140}-\log(11/5)
 <(\log\mathcal C)'<\frac15-\log2<-\frac{49}{100}.
\]
By the recurrence formula for the gamma function, $\mathcal C(4)=11/8$.
Since $\sqrt{31}-1$ and $\sqrt{32}-1$ both belong to $[4,14/3]$, we
integrate from $4$ to each point. Using $\sqrt{31}-5<4/7$ and
$\sqrt{32}-5>32/49$, respectively, we have
\begin{align*}
 \log\mathcal C(\sqrt{31}-1)&>\log(11/8)-20/63>0,\\
 \log\mathcal C(\sqrt{32}-1)&<\log(11/8)-8/25<0 .
\end{align*}

For completeness, we record the elementary inequalities used to estimate
the logarithms,
\[
 2(w+w^3/3)<\log z<2\left(w+\frac{w^3}{3(1-w^2)}\right),
 \qquad w=\frac{z-1}{z+1},\quad z>1,
\]
which follow by summing the odd power series. In particular,
$69/100<\log2<25/36$ and
$\log(11/5)=\log2+\log(11/10)<25/36+21/220<79/100$, where the estimate
for $\log(11/10)$ also follows from the trapezoidal rule. This completes
the proof.
\end{proof}

\section*{Acknowgement}
Xiang Li was supported by the National Natural Science Foundation of China
(Grant No.~12601193). Minbo Yang was partially supported by the National
Natural Science Foundation of China (Grant No.~12471114) and the Natural
Science Foundation of Zhejiang Province (Grant No.~LZ26A010002).

\medskip
\textbf{Data availability statement.} No datasets were generated or
analyzed in this study.

\textbf{Declaration on the use of AI tools.} The authors used ChatGPT
to assist in exploring research ideas and possible proof strategies,
and to improve the language of the Introduction. All mathematical
arguments and proofs were carefully checked and verified by the authors.
The manuscript was written and finalized by the authors, who take full
responsibility for its content.

\end{document}